\documentclass[11pt]{amsart}

\usepackage{graphicx}
\usepackage{overpic} % label things in pictures

\usepackage{tikz}
\usetikzlibrary {arrows.meta}
\usetikzlibrary{decorations.markings}

\usepackage{float} % for putting pictures where I want them to be

\usepackage[utf8]{inputenc}
\usepackage[T1]{fontenc}
\usepackage[main=english, ngerman]{babel}
\usepackage[a4paper, left=2.5cm, right=2.5cm, top=2.5cm, bottom=2.5cm]{geometry}

\usepackage{amsmath}
\usepackage{amsthm}

\usepackage{mdframed} % other variant of putting boxes

\usepackage{extarrows}
\usepackage{amssymb, mathtools}

\usepackage{graphicx}
\graphicspath{{./X pictures/}}

\usepackage{csquotes}
\usepackage[style=alphabetic]{biblatex}
\usepackage{hyperref}

\usepackage[all]{hypcap} % to be linked to the beginning of pictures

\usepackage{enumitem}

\newtheorem{lemma}{Lemma}[subsection]
\newtheorem{theorem}[lemma]{Theorem}
\newtheorem{proposition}[lemma]{Proposition}
\newtheorem{corollary}[lemma]{Corollary}

\newtheorem{theoremalpha}{Theorem}

\theoremstyle{definition} %not italic
\newtheorem{definition}[lemma]{Definition}
\newtheorem{remark}[lemma]{Remark}
\newtheorem{example}[lemma]{Example}
\newtheorem{notation}[lemma]{Notation}
\newtheorem{claim}[lemma]{Claim}

\newcommand{\Gp}[2]{
     \left\langle \, #1 \, \middle| \, #2 \, \right\rangle
    }
\newcommand{\mo}{^{-1}} %minus exponent
\newcommand{\mx}[1]{^{-#1}} %minus exponent

\DeclareMathOperator{\Cay}{Cay}
\DeclareMathOperator{\St}{St}
\DeclareMathOperator{\supp}{supp}
\DeclareMathOperator{\Sym}{Sym}
\DeclareMathOperator{\Area}{Area}

\DeclareMathOperator{\CAT}{CAT}
\DeclareMathOperator{\std}{std}

\tikzset{
  diagram arrow/.style={
    postaction={decorate},
    decoration={
      markings,
      mark=at position 0.58 with {\arrow{Stealth[length=1.6mm]}}
    }
  }
}

\tikzset{
  diagram arrow long/.style={
    postaction={decorate},
    decoration={
      markings,
      mark=at position 0.5 with {\arrow{Stealth[length=1.6mm]}}
    }
  }
}

\counterwithin*{equation}{lemma}

\title{The geometry of the word problem for T-RAAGs}
\date{}
\author{Marius Streiff}
\address{Marius Streiff: Technische Universität Berlin, Institut für Mathematik, Berlin, Germany}
\email{streiff@campus.tu-berlin.de}

\begin{document}

\begin{abstract}
    In this article, we use van Kampen diagrams and the structure of the dual curves in these diagrams to study the word problem in twisted right-angled Artin groups (T-RAAGs). We present two similar solutions to the word problem in T-RAAGs, one for words over the standard generating set and one for words over the set of syllables. Both solutions are given by implementable algorithms and rely on a normal form for elements in T-RAAGs. We then use these results to show that the Cayley graphs of a T-RAAG and its underlying RAAG, with respect to their standard generating sets, are isomorphic as undirected graphs. Among other things, this implies that the Cayley graph of a T-RAAG is a median graph, which in turn has several consequences, including a solution to the conjugacy problem. \\
    \\
    \textit{Keywords.} T-RAAGs, van Kampen diagrams, word problem, Cayley graph \\
    \textit{2020 Mathematics Subject Classification.} Primary 20F10; Secondary 20F36.
\end{abstract}
\maketitle

\vspace{-0.9cm}

\section{Introduction}
Given a finite simple graph $\Gamma$, one defines a \emph{right-angled Artin group} (RAAG) $A(\Gamma)$ via a presentation by taking the vertices of the graph as generators and adding a commutator relation between two generators if and only if there is an edge between the corresponding vertices in the graph. RAAGs have very good algorithmic properties; for instance, the word and conjugacy problem are solvable in linear time by Crisp, Godelle, and Wiest \cite[Theorem 22]{CrispGodelleWiest2009}, and the isomorphism problem within the class of RAAGs is solvable
by Droms \cite{dromsisomorphismproblemraags}.

In this article, we focus on the word problem in \emph{twisted right-angled Artin groups} (T-RAAGs). We generalize the notion of a RAAG by generalizing the defining graph. Instead of allowing only finite simple graphs, we allow finite mixed graphs as the defining graph. A \emph{mixed graph} is a graph without loops and double edges such that every edge is either an undirected edge or a directed edge that points to one of the vertices. A mixed graph without directed edges is a simple graph.

Now, as before, we take the vertices of the mixed graph as generators of our group, and for each undirected edge in the graph, we add a commutator relation. Moreover, for every directed edge that connects two vertices $v,w$ and ends at $w$, we add a \emph{Klein relation}, i.e., the relation $v w v w\mo = 1$ to the set of relations. The group we obtain is called a \emph{twisted right-angled Artin group} (T-RAAG). If the graph contains no directed edges, the group defined by it is a RAAG.

The notion of a twisted Artin group, which includes T-RAAGs, was introduced by Clancy and Ellis \cite{ClancyEllis2010twistedartingroups}. More on T-RAAGs can be found, for example, in the work of Foniqi \cite{foniqiartinandtwistedartingroups,foniqi2024twistedrightangledartingroups}. Unlike RAAGs, T-RAAGs have not been studied for a long time and much less is known about them.

There is another generalization of RAAGs that will play a role in this article: Given a finite simple graph $\Gamma$ and a collection of groups indexed by the vertices of the graph, the \emph{graph product} of these groups is the quotient of the free product of the groups by the normal subgroup generated by all commutators of elements $g,h$ that lie in adjacent vertex groups. If every vertex group is infinite cyclic, the graph product is the RAAG based on $\Gamma$. \\

In this article, we give a new and geometric solution to the word problem in T-RAAGs. We then use this to derive that the Cayley graphs of a T-RAAG and its underlying RAAG are isomorphic as undirected graphs. The main tool to study the word problem are \emph{diagrams}, which are planar $2$-complexes whose $2$-cells are squares and triangles (See Section \ref{subsec1.1} for a precise definition.). We work with two different presentations for a T-RAAG $T(\Gamma)$ (for some finite mixed graph $\Gamma$) and we call them $\mathcal{Q}_{\std}$ and $\mathcal{Q}$, respectively. Depending on the group presentation, diagrams contain either only squares or squares and triangles. Those two different points of view on a geometric (diagrammatic) level correspond to whether we regard representatives of group elements as words over the standard generators and their inverses $V^\pm$, or over the set of syllables $S = \{v^n \; | \; v \in V, \; n \in \mathbb{Z}_{\neq 0}\}$. The first point of view is the one normally considered when working with RAAGs \cite{CrispGodelleWiest2009}, and the second one is used more often when working with graph products of groups \cite{genevois2019geometryvankampendiagrams}. As theorems for words over $V^\pm$ are often easier to prove but necessary to prove theorems for words over $S$, and theorems for words over $S$ are often stronger in their statement, we consider both perspectives in this article, giving a more complete picture.

\begin{figure}[htbp]
    \centering
    \input{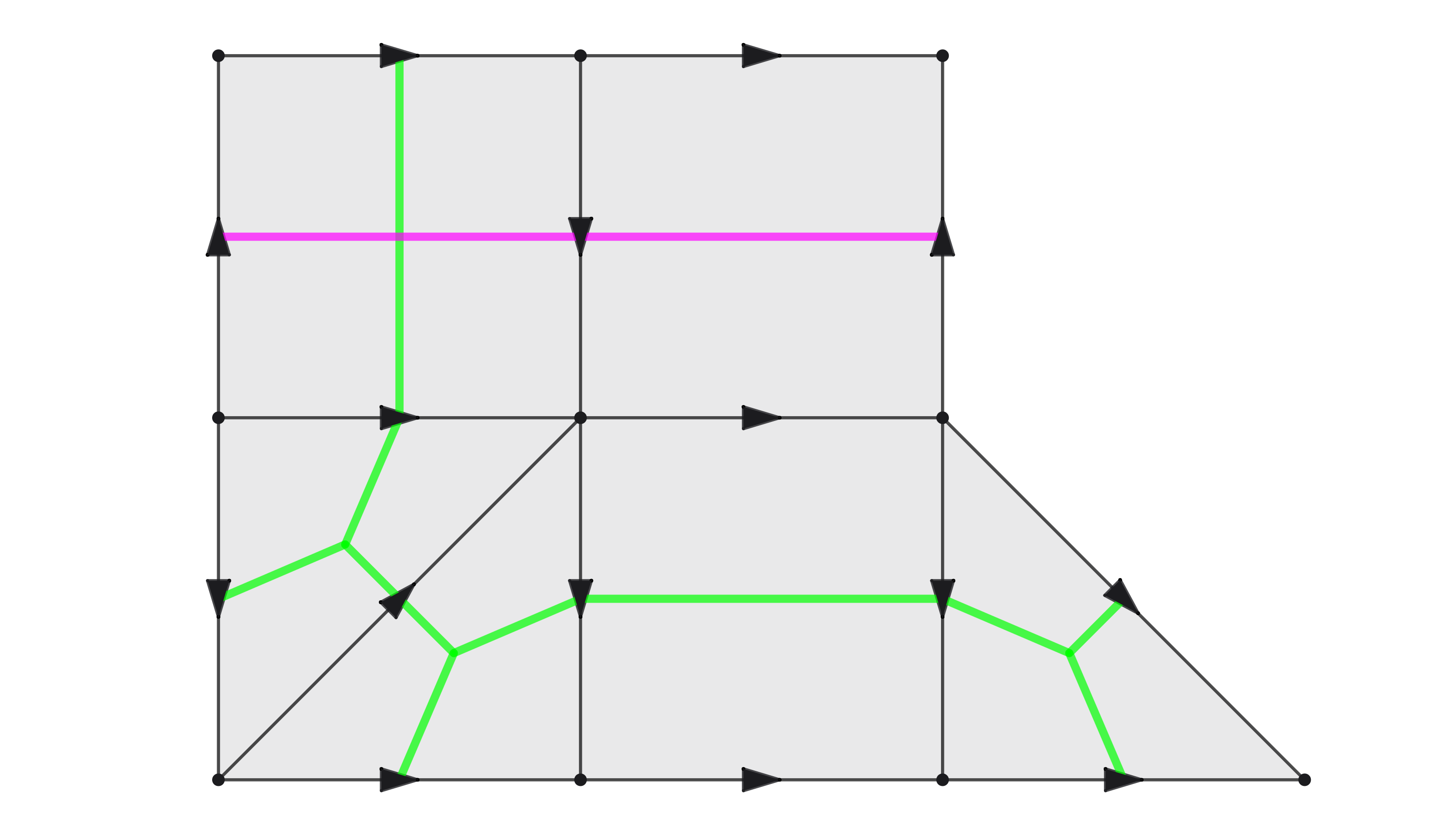}
    \input{X_pictures/X5_dual_curve_2}
    \caption{Some dual curves in a diagram $\Delta_1$ over $\mathcal{Q}$ and a diagram $\Delta_2$ over $\mathcal{Q}_{\std}$.}
    \label{fig:dualcurves}
\end{figure}

The tool to study diagrams will be $\emph{dual curves}$. For a given diagram $D$ over $\mathcal{Q}$ a \emph{dual curve} is a minimal subset (with respect to inclusion) $\alpha \subset D$ that satisfies the following three conditions:
    \begin{enumerate}[label=(\roman*), font=\normalfont]
        \item For every edge $e \subset D$, the intersection $\alpha \cap e$ is either empty or the midpoint of $e$ and there is an edge in $D$ such that the intersection with $\alpha$ is non-empty.
        \item For every square $C \subset D$, if $\alpha$ contains the midpoint of an edge of $C$ then it contains the segment in $C$ which links the midpoint to the midpoint of the opposite edge.
        \item For every triangle $T \subset D$, if $\alpha$ contains the midpoint of an edge of $T$ then it contains the three segments which link the center of $T$ to the midpoints of all its edges.
    \end{enumerate}
For the technical details of this definition, see Section \ref{subsec1.1}.
See Figure \ref{fig:dualcurves} for an example of some dual curves in a diagram over $\mathcal{Q}$ and in a diagram over $\mathcal{Q}_{\std}$.
The use of dual curves to understand the geometry of diagrams in the context of the word problem is inspired by an article by Genevois about graph products of groups \cite{genevois2019geometryvankampendiagrams}.

Studying these dual curves in simply connected diagrams over $\mathcal{Q}_{\std}$ leads to the two main results of this article, providing a normal form for elements in T-RAAGs. This normal form is given by \emph{reduced} words. A word over $V^\pm$ is called reduced if no two \emph{letters} (elements in $V^\pm$) in it can be joined. That is, there does not exist a sequence of commutation relations $ab=ba$ or Klein relations $ab=ba\mo$ for letters $a,b$ that can be applied to the word such that after their application a letter and its inverse are written next to each other. The two theorems that provide the normal form can then be stated as follows:

\begin{theoremalpha}[Theorem \ref{thmreducedminimalwordlength}]
\label{theoremalphaA}
    Let $w \in (V^\pm)^*$ be a word representing $g \in T(\Gamma)$. Then $w$ is reduced if and only if it has minimal word length among all words representing $g$.
\end{theoremalpha}

\begin{theoremalpha}[Theorem \ref{thmreducedwordsintraagsgeneratorshuffle}]
\label{theoremalphaB}
    Every element $g \in T(\Gamma)$ can be represented by a reduced word $w = v_1 \dots v_n \in (V^\pm)^*$. Moreover, if there exist two reduced words $u,v \in (V^\pm)^*$ representing $g$, we can obtain one word from the other via a finite sequence of letter shuffling.
\end{theoremalpha}
In Theorem \ref{theoremalphaB}, \emph{letter shuffling} refers to applying commutation or Klein relations as above.

By considering diagrams over $\mathcal{Q}$ and the dual curves therein, we are then able to extend the previous theorems to analogous theorems for words over syllables: 
\begin{theoremalpha}[Theorem \ref{thmreducedminimalsylllength}]
\label{theoremalphaC}
    Let $w \in S^*$ be a word representing $g \in T(\Gamma)$. Then $w$ is reduced if and only if it has minimal syllable length among all words that represent $g$.
\end{theoremalpha}
\begin{theoremalpha}[Theorem \ref{thmreducedwordsintraagssyllshuffle}]
\label{theoremalphaD}
    Every element $g \in T(\Gamma)$ can be represented by a reduced word $w = w_1 \dots w_n \in S^*$. Moreover, if there exist two reduced words $u,v \in S^*$ representing $g$, then we can obtain one word from the other via a finite sequence of syllable shuffling.
\end{theoremalpha}
In Theorems \ref{theoremalphaC} and \ref{theoremalphaD}, a word over $S$ is called \emph{reduced} if no two syllables can be joined, that is, there does not exist a sequence of commutation relations $a^nb^m=b^ma^n$ or Klein relations $a^nb^m=b^ma^{(-1)^m n}$ that can be applied to the word so that in the end two syllables of the same (standard) generator are written next to each other. Applying these relations is also called \emph{syllable shuffling}. 
Each of these theorems then implies that the word problem in T-RAAGs can be solved by joining letters (or syllables, respectively) and freely reducing the word as long as possible, and then checking whether the reduced word obtained by that is the empty word.

Theorems \ref{theoremalphaA} and \ref{theoremalphaB} can be deduced as corollaries of Theorems \ref{theoremalphaC} and \ref{theoremalphaD} and Theorems \ref{theoremalphaC} and \ref{theoremalphaD} have been proven in two different ways by Foniqi \cite{foniqiartinandtwistedartingroups,foniqi2024twistedrightangledartingroups}. Also, the majority of the techniques that we use to prove the four theorems are inspired by the article by Genevois mentioned above \cite{genevois2019geometryvankampendiagrams}. Nevertheless, our proofs are novel and give a geometric perspective on the word problem in T-RAAGs rather than a combinatorial or algebraic one. Of course, the results about dual curves in diagrams over $\mathcal{Q}_{\std}$ and $\mathcal{Q}$, such as Proposition \ref{propnohomtrivcircleoverq}, are interesting by themselves and certainly useful for further investigations concerning for example the conjugacy problem or generalizations of T-RAAGs. In addition, Theorems \ref{theoremalphaA} and \ref{theoremalphaB} and Theorems \ref{theoremalphaC} and \ref{theoremalphaD} nicely show the two different views on representatives for elements in a T-RAAG.

After focusing on the word problem, we want to apply the results we obtained and take a closer look at the Cayley graphs of T-RAAGs. Here we prove the following.

\begin{theoremalpha}[Theorem \ref{thmcayraagcongcaytraag}]
\label{theoremalphaH}
    Let $\Gamma$ be a finite mixed graph and $\bar{\Gamma}$ its underlying simple graph. Then $$\Cay(T(\Gamma),V) \cong \Cay(A(\bar{\Gamma}),V)$$ as undirected graphs.
\end{theoremalpha}
The underlying simple graph is obtained from a mixed graph by converting every directed edge into an undirected edge.

This theorem, together with a proof, has already been stated in an article by Foniqi \cite{foniqi2024twistedrightangledartingroups}, however, the proof does not work as stated. See Remark \ref{remcayleygraphproofofislamdoesn'twork} for details. To the best of our knowledge, no other proof has been found so far.

Cayley graphs of RAAGs are (with respect to the standard generating set) median graphs \cite[Theorem 15.1.1]{genevoismediangraphs}, that are graphs such that for every three pairwise distinct vertices there exists a unique median, i.e. a vertex that lies on a geodesic between any two of the three vertices. Thus, it is a corollary of Theorem \ref{theoremalphaH} that T-RAAGs (with respect to the standard generating set) also have median Cayley graphs.

Moreover, median graphs are precisely the $1$-skeletons of $\CAT(0)$ cube complexes \cite[Theorem 6.1]{Chepoi2000}. More precisely, the $1$-skeleton of a $\CAT(0)$ cube complex is a median graph, and the cube completion of a median graph is a $\CAT(0)$ cube complex. Here, the cube completion is the cube complex obtained by filling in every subgraph that is isomorphic to the $1$-skeleton of an $n$-cube by an $n$-cube for every $n \in \mathbb{N}_{\geq 2}$. It follows from the thesis of Casella \cite[Proposition 3.19]{Cassella2024} that the action of $T(\Gamma)$ on its Cayley graph extends to a geometric action on the cube completion of the Cayley graph, making $T(\Gamma)$ a $\CAT(0)$ group. The fact that T-RAAGs have this property has been shown by Casella \cite[Theorem 4.21]{Cassella2024}; Theorem \ref{theoremalphaH} gives an alternative proof of this fact. 
Being $\CAT(0)$ has many useful implications. One of them is an exponential bound on a shortest conjugator for two conjugate elements of fixed length \cite[Theorem 1.12]{BridsonHaefliger1999}. This yields a solution to the conjugacy problem.

A second implication of Theorem \ref{theoremalphaH} is that a T-RAAG is always (quasi-)isometric to its underlying RAAG. This implies that all the results for RAAGs that hold up to quasi-isometry can be transferred to T-RAAGs. For example, the spherical and geodesic growth rates of a T-RAAG are equal to the growth rates of its underlying RAAG. \\

\noindent
\textbf{Outline.} The structure of the article is as follows. In Section \ref{subsec1.1} we introduce the notation and basic results that we need in the later chapters. We define (among others) T-RAAGs, diagrams, dual curves, and a function on words that keeps track of inversions that might happen when syllables are shuffled. In Section \ref{subsec1.2} we focus on the word problem in T-RAAGs. We first prove Theorems \ref{theoremalphaA} and \ref{theoremalphaB} and in the second subsection Theorems \ref{theoremalphaC} and \ref{theoremalphaD}. 
In Section \ref{subsec1.3} we introduce median graphs and finish by proving Theorem \ref{theoremalphaH}. \\

\noindent
\textbf{Statement about AI usage.} No AI tools were used for making any conjectures, proving any results or generating any examples.
No AI tools were used for any aspects of the writing or editing of this article. \\

\noindent
\textbf{Acknowledgements.} This project grew out of the author's Master's thesis at the University of Heidelberg. He thanks Petra Schwer for her supervision of the thesis. The author also thanks 
Paula Conrad, Islam Foniqi, and Anthony Genevois for helpful discussions, as well as Islam Foniqi and Laura Ciobanu for their comments.

\section{Preliminaries} \label{subsec1.1}
\subsection{Notation}
We denote by $\mathbb{N}$ the natural numbers including $0$; so $\mathbb{N} = \{0,1,2,3,\dots\}$.

For a set $A$, let $A^*$ denote the corresponding free monoid -- that is, the set of all words over $A$, including the empty word $\epsilon$. For a word $w \in A^*$, we denote its length by $l(w)$, which is the number of letters used to write it.

For a subset $X$ of a group, let $X\mo = \{ x\mo \; | \;  x \in X \}$ and $X^\pm = X \sqcup X \mo$. Our groups will be given by presentations $G = \Gp{S}{R}$, so any element $g \in G$ can be written as a word over $S^\pm$. 

For a group $G = \Gp{S}{R}$ and words $u,v \in (S^\pm)^*$, we denote by $u = v$ the equality of words and by $u =_G v$ the equality of group elements represented by $u$ and $v$.

For a group element $g$ in $G = \Gp{S}{R}$, let the length of $g$, denoted by $|g|_S$, be the length of a shortest representative word over $S^\pm$ for the element $g$, i.e. 
$$
|g|_S = \min\{ l(w) \; | \; w \in (S^\pm)^*, \; w =_G g \};
$$ 
if $S$ is clear from the context or fixed, we write $|g|$. We denote by $g = h$ the equality of group elements $g$ and $h$.

A simple graph is an ordered pair $(V,E)$ where $V$ is a set (the set of vertices of the graph) and $E$ is a subset of the power set of $V$ (the set of edges of the graph), where each set in $E$ contains exactly two elements. The simplicity refers to the fact that there do not exist double edges (no set appears twice in the power set) or loops (no subset of the powerset contains a vertex twice). As the elements of $E$ are sets and not ordered pairs, the edges of $\Gamma$ are undirected.

An (oriented) path in $(V,E)$ is a sequence of vertices $x_0, x_1, \dots , x_n$ such that, for every $i$ in $\{0,\dots,n-1\}$, the vertices $x_i$ and $x_{i+1}$ are adjacent. We denote it by $(x_0,\dots ,x_n)$ and its length is the natural number $n$. A path $(x_k, \dots, x_l)$ for $0 \leq k \leq l \leq n$ is then called a subpath of $(x_0, \dots, x_n)$. If $x_0 = x_n$, the path is called an (oriented) $n$-cycle.

A graph is connected if any two vertices are the endvertices of a path. The distance $d(x,y)$ between two vertices $x,y$ in a connected graph is the smallest number $n \in  \mathbb{N}$ such that there exists a path of length $n$  from $x$ to $y$. A path between $x$ and $y$ of length $d(x,y)$ is a geodesic. We will also consider paths in the $1$-skeleton of a $2$-complex; if we do so, we will call the subset of the $2$-complex that corresponds to the sequence of vertices a path as well.

A segment is a topological space that is homeomorphic to the closed interval $[0,1]$.

\subsection{Twisted right-angled Artin groups}

Right-angled Artin groups are defined by a finite simple graph as follows.

\begin{definition}[Right-angled Artin group]
    Let $\Gamma = (V,E)$ be a finite simple graph. Then 
    $$
    A(\Gamma) = \Gp{V}{aba^{-1}b^{-1} \text{ if } \{a,b\} \in E}               
    $$
    is the \emph{right-angled Artin group (RAAG)} based on $\Gamma$.
\end{definition}

To generalize RAAGs to T-RAAGs one generalizes the notion of the defining finite simple graph and works with mixed graphs instead.

\begin{definition}[Mixed graph]
    A \emph{mixed graph} $\Gamma$ is a quintuple $\Gamma = (V,E,D,o,t)$, where $V$ and $E$ are the vertex set and the edge set, respectively, of a simple graph $\bar{\Gamma} = (V,E)$, which we call the \emph{underlying graph}. Further, $D \subset E$ is the set of \emph{directed edges} of $\Gamma$ and $o: D \xrightarrow{} V$ and $t: D \xrightarrow{} V$ give the \emph{origin} and \emph{terminus} of a directed edge, respectively. For $e = \{x,y\}\in D$ we have $o(e), t(e) \in \{x,y\}$ and $o(e) \neq t(e)$.  
\end{definition}

\begin{notation}
    Let $\Gamma = (V,E,D,o,t)$ be a mixed graph.
    \begin{enumerate}[label=(\roman*), font=\normalfont]
        \item If $e = \{x,y\}$ is an undirected edge, i.e. $e \in E \setminus D$, we write $e = [x,y] = [y,x]$.
        \item If $e = \{x,y\}$ is a directed edge, i.e. $e \in D$, we write $e = [o(e),t(e) \rangle$. In this case either $e = [x,y \rangle$ or $e = [y,x \rangle$.
    \end{enumerate}
    Geometrically, we represent the respective edges $[x,y]$ and $[x,y\rangle$ as follows: 
    
    $$
    \begin{tikzpicture}
        \draw (0,0) -- (2,0);
        \filldraw (0,0) circle (2pt) node[anchor=east]{$x$};
        \filldraw (2,0) circle (2pt) node[anchor=west]{$y$};
    \end{tikzpicture} \qquad
    \begin{tikzpicture}
        \draw [-{Stealth[length=2mm]}] (0,0) -- (1.1,0);
        \draw (1,0) -- (2,0);
        \filldraw (0,0) circle (2pt) node[anchor=east]{$x$};
        \filldraw (2,0) circle (2pt) node[anchor=west]{$y$};
    \end{tikzpicture}
    $$
\end{notation}

We are now able to introduce the main class of groups we will be working with in this article.

\begin{definition}[Twisted right-angled Artin group]
    \label{deftraags}
    Let $\Gamma = (V,E,D,o,t)$ be a finite mixed graph. Then 
    $$
    T(\Gamma) = \Gp{V}{aba^{-1}b^{-1} \text{ if } [a,b] \in E \quad \text{and} \quad abab^{-1} \text{ if } [a,b\rangle \in E}               
    $$
    is the \emph{twisted right-angled Artin group (T-RAAG)} based on $\Gamma$. Relations of the first kind will be called \emph{commutator relations}, and relations of the second kind will be called \emph{Klein relations}.
\end{definition}

\begin{remark}
    If $D = \emptyset$, then $\Gamma$ has no directed edges, hence $T(\Gamma)$ has only commutator relations, and thus is a right-angled Artin group (RAAG).
\end{remark}

\begin{example}
    Let $\Gamma_1$ and $\Gamma_2$ be given as follows:
    $$
    \begin{tikzpicture}
        \node[text width=2cm, anchor=west, right] at (-6.5,0.86)
        {$\Gamma_1 =$};
        \draw (-4,0.86) -- (-3,0.86);
        \draw [-{Stealth[length=2mm]}] (-5,0.86) -- (-3.9,0.86);
        \filldraw (-5,0.86) circle (2pt) node[anchor=north]{$a_1$};
        \filldraw (-3,0.86) circle (2pt) node[anchor=north]{$b_1$};
        \node[text width=2cm, anchor=west, right] at (-1.5,0.86)
        {$\Gamma_2 =$};
        \draw (1,0) -- (2,0);
        \draw (2,0) -- (1,1.73); %sqrt(3)
        \draw (1,1.73) -- (0,0);
        \draw [-{Stealth[length=2mm]}] (0,0) -- (1.1,0);
        \filldraw (0,0) circle (2pt) node[anchor=north]{$a_2$};
        \filldraw (2,0) circle (2pt) node[anchor=north]{$b_2$};
        \filldraw (1,1.73) circle (2pt) node[anchor=south]{$c_2$};
     \end{tikzpicture}
    $$
    Then we have that $T(\Gamma_1)$ is isomorphic to the fundamental group of the Klein bottle, so
    $$ T(\Gamma_1) = \Gp{a_1, b_1}{a_1b_1a_1b_1 \mo} \quad \text{and} \quad T(\Gamma_2)  \cong T(\Gamma_1)\times \mathbb{Z}.$$ 
\end{example}

\begin{remark}
    For RAAGs, the isomorphism problem is solved \cite{dromsisomorphismproblemraags}. Two RAAGs are isomorphic if and only if their defining graphs are isomorphic. In T-RAAGs this is not the case as can be seen from the following example given in an article by Blumer and Weigel \cite[Observation 6.3]{blumerweigelcat0}. Let $\Gamma_1$ and $\Gamma_2$ be the mixed graphs defined as follows:
    
    $$
    \begin{tikzpicture}
        \node[text width=6cm, anchor=west, right] at (-1.5,0)
        {$\Gamma_1 =$};
        \draw (0,0) -- (2,0);
        \draw (3,0) -- (4,0);
        \draw [-{Stealth[length=2mm]}] (2,0) -- (3.1,0);
        \filldraw (0,0) circle (2pt) node[anchor=north]{$a$};
        \filldraw (2,0) circle (2pt) node[anchor=north]{$b$};
        \filldraw (4,0) circle (2pt) node[anchor=north]{$c$};
    \end{tikzpicture} \qquad  
    \begin{tikzpicture}
        \node[text width=6cm, anchor=west, right] at (-1.5,0)
        {$\Gamma_2 =$};
        \draw (0,0) -- (1,0);
        \draw [-{Stealth[length=2mm]}] (2,0) -- (0.9,0);
        \draw (3,0) -- (4,0);
        \draw [-{Stealth[length=2mm]}] (2,0) -- (3.1,0);
        \filldraw (0,0) circle (2pt) node[anchor=north]{$x$};
        \filldraw (2,0) circle (2pt) node[anchor=north]{$y$};
        \filldraw (4,0) circle (2pt) node[anchor=north]{$z$};
    \end{tikzpicture}
    $$
    Now consider the maps $f: T(\Gamma_1) \rightarrow T(\Gamma_2)$ and $g: T(\Gamma_2) \rightarrow T(\Gamma_1)$ given by $$f(a) = xz\mo, \, f(b) = y, \, f(c) = z \quad \text{and} \quad g(x) = ac, \, g(y) = b, \, g(z) = c.$$ Then $g$ and $f$ are well-defined group homomorphisms and also inverses of each other, so $T(\Gamma_1)$ is isomorphic to $T(\Gamma_2)$.
    
    So far, the isomorphism problem for T-RAAGs has only been solved for a proper subclass of all T-RAAGs, called 'Droms T-RAAGs' \cite[Theorem 1.4]{blumer2025dromstheoremstwistedrightangled}, but not in full generality.
\end{remark}

\subsection{Diagrams}

We now introduce a geometric tool to study the word problem in a group given by some presentation.
    
\begin{definition}[Diagram]
    Let $\mathcal{P} = \Gp{X}{R}$ be a group presentation and $D$ a finite 2-complex embedded in the euclidean plane $\mathbb{R}^2$.
    \begin{enumerate}[label=(\roman*), font=\normalfont]
        \item If $\Lambda$ is a set, we say the edges of $D$ are \emph{labeled by elements of $\Lambda$} if there is a (not necessarily injective or surjective) map $\lambda$ from the set of edges of $D$ to $\Lambda$. For an edge $e$ of $D$ we call $\lambda(e) \in \Lambda$ the \emph{label} of $e$.
        \item We say the edges of $D$ are \emph{oriented} if the edges of $D$ are labeled by elements of \\ $\{(v,u) \; | \; v \text{ and } u \text{ are the two endpoints of an edge of } D \}$ such that the label of an edge contains its endpoints.
    \end{enumerate}
    Let the edges of $D$ be oriented and labeled by elements of $X$. An oriented path $\gamma$ in the $1$-skeleton of $D$ can be written as a concatenation $e_1 ^{\epsilon_1} \dots e_n ^{\epsilon_n}$, where each $e_i$ is an edge and $\epsilon_i = 1$ if the orientation of $e_i$ matches the order of the two endvertices of $e_i$ in $\gamma$ and $\epsilon_i = -1$ if not.
    \begin{enumerate}[resume, label=(\roman*), font=\normalfont]
        \item The word that is \emph{labeling} $\gamma$ is $\lambda(e_1) ^{\epsilon_1} \dots \lambda(e_n) ^{\epsilon_n}$.
        \item If, for every 2-cell $F$ of $D$, the word labeling the shortest oriented path in the boundary of $F$ (an arbitrary base point and an arbitrary orientation being fixed) is a cyclic permutation of a relation of $R$ or the inverse of a cyclic permutation of a relation of $R$, then $D$ is a \emph{diagram} over $\mathcal{P}$.
        \item The $\emph{area}$ of a diagram $D$ is the number of its $2$-cells and we denote it by $\Area(D)$.
        \item The \emph{boundary} of $D$ is the intersection of $D$ with the closure of $\mathbb{R}^2 \setminus D$.
        \item A \emph{subdiagram} of a diagram $D$ is a subcomplex of $D$ where every edge is labeled and oriented the same as in $D$. As $D$ is a diagram, every subdiagram is also a diagram.
    \end{enumerate}
\end{definition}

Now, we want to define a special class of diagrams that encode words that are trivial in the group defined by the presentation $\mathcal{P}$.

\begin{definition}[Van Kampen diagram]
    Let $\mathcal{P} = \Gp{X}{R}$ be a group presentation. 
    \begin{enumerate}[label=(\roman*), font=\normalfont]
        \item A \emph{van Kampen diagram} over $\mathcal{P}$ is a simply connected diagram $D$ over $\mathcal{P}$ with a fixed vertex in its boundary.
        \item A \emph{boundary cycle} of a van Kampen diagram $D$ is an oriented cycle $\alpha$ of minimal length in the $1$-skeleton of $D$ which contains all the edges in the boundary of $D$ and does not cross itself. That is, if $e$ and $e'$ are consecutive edges of $\alpha$ with $e$ ending at a vertex $v$, then $e\mo$ and $e'$ are adjacent in the cyclically ordered set of all edges of $D$ starting at $v$.
        \item The \emph{label} of the boundary of a van Kampen diagram $D$ is the word labeling the boundary cycle of $D$ which begins at the fixed vertex of $D$ and which turns around $D$ clockwise.
    \end{enumerate}
\end{definition}

The connection between van Kampen diagrams and the word problem is explicitly set out in the following proposition.

\begin{proposition}[{\cite[Theorem V.1.1 and Lemma V.1.2]{lyndonschuppcombinatorialgrouptheory}}]
\label{propvankampendiagramifftrivial}
    Let $\mathcal{P} = \Gp{X}{R}$ be a group presentation of a group $G$ and $w \in (X^{\pm})^*$ a non-empty word. There exists a van Kampen diagram over $\mathcal{P}$ with boundary label $w$ if and only if $w =_G 1$.
\end{proposition}

\begin{example}
    Let $\mathcal{P} = \Gp{a,b,c}{aba\mo b\mo, bcbc\mo b\mo c\mo}$. Then a diagram and a van Kampen diagram over $\mathcal{P}$ are given by $\Delta_1$ and $\Delta_2$ in Figure \ref{fig:diagrams}, respectively. The label of the boundary of $\Delta_2$ is $c^2bcb\mx{2} ab^2a^2b\mx{2} a\mx{3} c\mo b\mo$.
    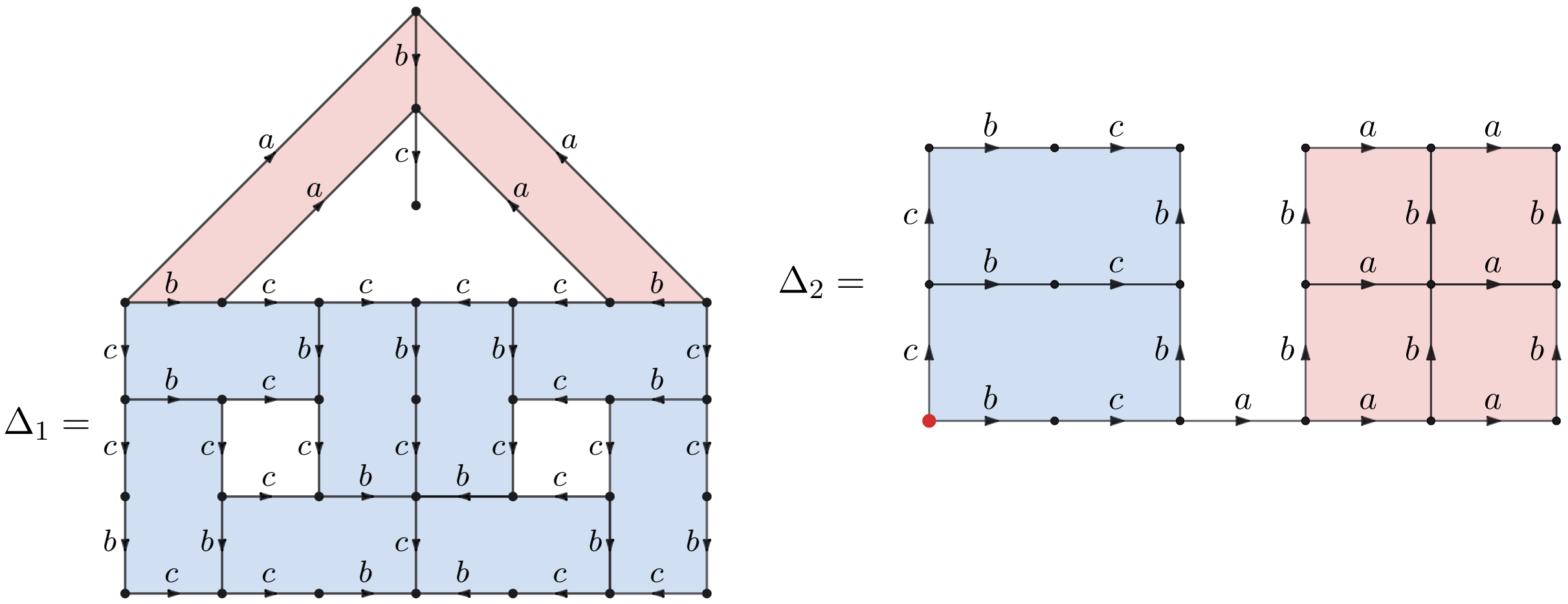
\begin{figure}[htbp]
        \centering
        \begin{minipage}{0.44\textwidth}
            %\vspace{0.6cm}
            \begin{overpic}[width=\linewidth]{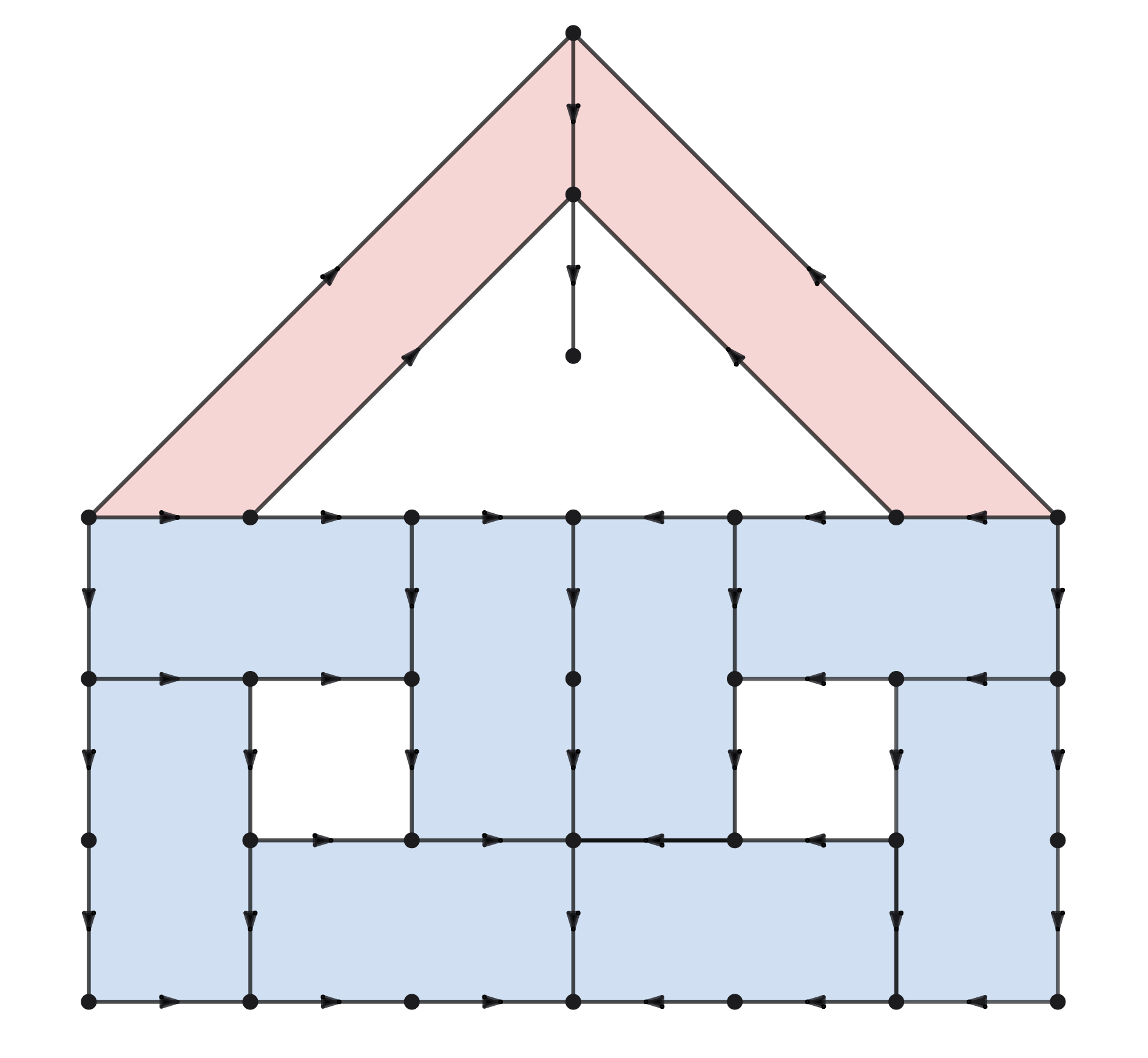}
            \put(-10, 28){$\Delta_1 = $}

            \put(13.4, 6.5){\footnotesize $c$}
            \put(27.5, 6.5){\footnotesize $c$}
            \put(41.6, 6.5){\footnotesize $b$}
            \put(55.7, 6.5){\footnotesize $b$}
            \put(69.8, 6.5){\footnotesize $c$}
            \put(83.9, 6.5){\footnotesize $c$}

            \put(4.5, 11){\footnotesize $b$}
            \put(18.6, 11){\footnotesize $b$}
            \put(46.8, 11){\footnotesize $c$}
            \put(75, 11){\footnotesize $b$}
            \put(89.1, 11){\footnotesize $b$}

            \put(27.5, 20.5){\footnotesize $c$}
            \put(41.6, 20.5){\footnotesize $b$}
            \put(55.7, 20.5){\footnotesize $b$}
            \put(69.8, 20.5){\footnotesize $c$}

            \put(4.5, 25){\footnotesize $c$}
            \put(18.6, 25){\footnotesize $c$}
            \put(32.7, 25){\footnotesize $c$}
            \put(46.8, 25){\footnotesize $c$}
            \put(60.9, 25){\footnotesize $c$}
            \put(75, 25){\footnotesize $c$}
            \put(89.1, 25){\footnotesize $c$}

            \put(13.4, 34.5){\footnotesize $b$}
            \put(27.5, 34.5){\footnotesize $c$}
            \put(69.8, 34.5){\footnotesize $c$}
            \put(83.9, 34.5){\footnotesize $b$}

            \put(4.5, 39){\footnotesize $c$}
            \put(32.7, 39){\footnotesize $b$}
            \put(46.8, 39){\footnotesize $b$}
            \put(60.9, 39){\footnotesize $b$}
            \put(89.1, 39){\footnotesize $c$}

            \put(13.4, 48.5){\footnotesize $b$}
            \put(27.5, 48.5){\footnotesize $c$}
            \put(41.6, 48.5){\footnotesize $c$}
            \put(55.7, 48.5){\footnotesize $c$}
            \put(69.8, 48.5){\footnotesize $c$}
            \put(83.9, 48.5){\footnotesize $b$}

            \put(27, 69.5){\footnotesize $a$}
            \put(34, 62.5){\footnotesize $a$}
            \put(64, 62.5){\footnotesize $a$}
            \put(71, 69.5){\footnotesize $a$}
            \put(46.8, 81.5){\footnotesize $b$}
            \put(46.8, 67.5){\footnotesize $c$}

        \end{overpic}
        %,grid,tics=10
        \end{minipage}
%        \hfill
        \begin{minipage}{0.55\textwidth}
            \hspace{0.4cm}
            \input{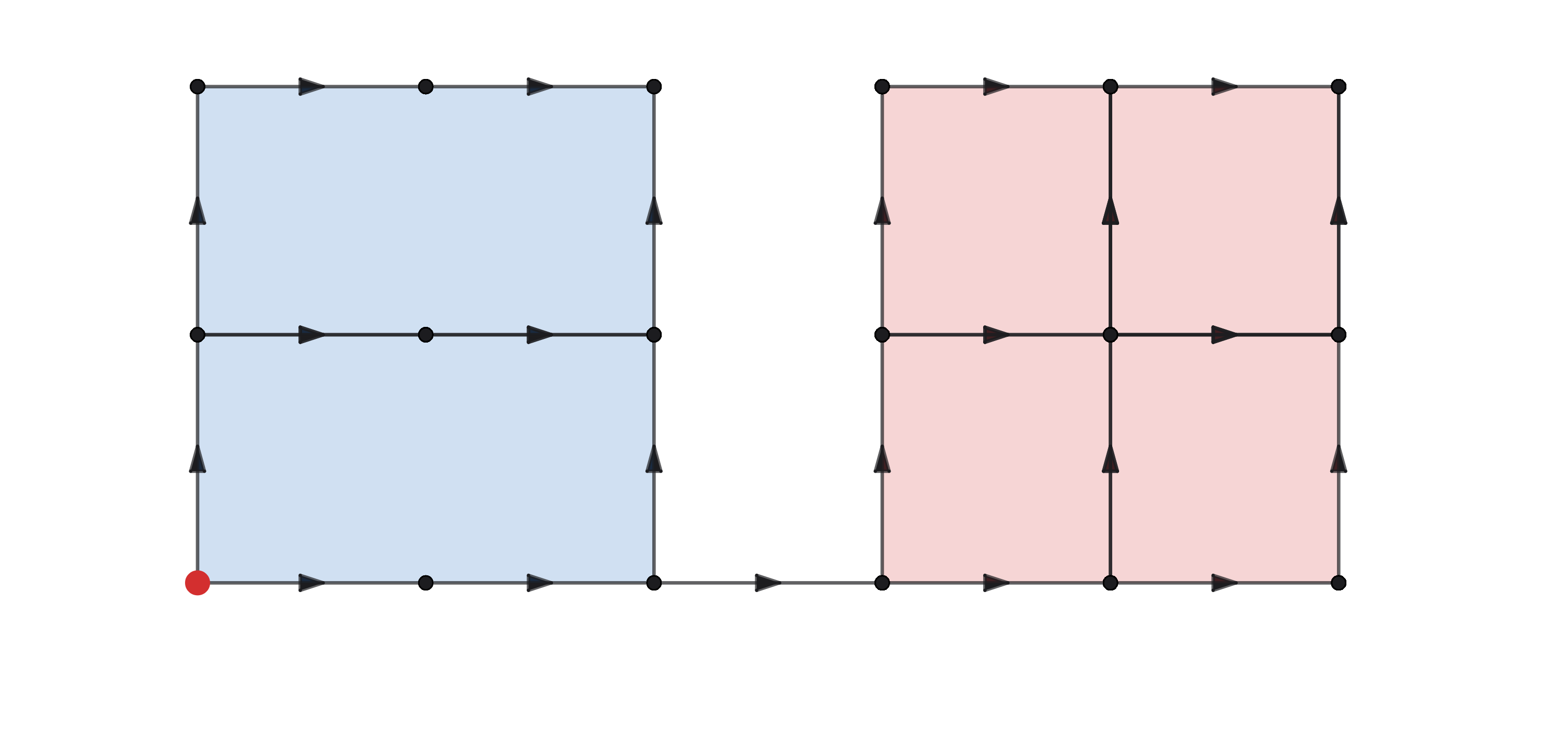}
        \end{minipage}
        \caption{A diagram $\Delta_1$ and a van Kampen diagram $\Delta_2$ over $\mathcal{P}$. The $2$-cells are colored by the relation they correspond to. The orientation of an edge is represented by an arrow that points at the vertex that comes second in the respective ordered pair.}
        \label{fig:diagrams}
    \end{figure}
\end{example}

%%%%%%%%%%%%%%%%%%%%%%%%%%%%%%%%%%%%%%%%%%%%%%%%%%%%%%%%%

\subsection{Dual curves}

If we do not say otherwise, from now on $\Gamma = (V,E,D,o,t)$ will be a finite mixed graph.

From this section on, we will work with diagrams over two different presentations of a T-RAAG. The first presentation is the one given in Definition \ref{deftraags}. We call this presentation $\mathcal{Q}_{\std}$. The second presentation is given below.

\begin{notation}
    We define the following presentation. We write $v^{-n}$ for $(v^n) \mo$.
    $$
    \mathcal{Q} = \Gp{v^n \quad \text{for each} \; v \in V, \; n \in \mathbb{N}_+}{
    \begin{aligned}
        & u^n v^m u^{-n} v^{-m} \quad \text{for all} \; n,m \in \mathbb{N}_+ \quad \text{if} \; [u,v] \in E, \\
        & u^n v^m u^{(-1)^{m+1} n} v^{-m} \quad \text{for all} \; n,m \in \mathbb{N}_+ \quad \text{if} \; [u,v\rangle \in E, \\
        & v^k v^l v^{-(k+l)} \quad \text{for all} \; k,l \in \mathbb{N}_+
    \end{aligned}
    }
    $$
    If not mentioned otherwise, 'generator' of $T(\Gamma)$ does not refer to a generator in $\mathcal{Q}$ but in $\mathcal{Q}_{\std}$.
\end{notation}

\begin{remark}
    The above presentation defines a T-RAAG that is canonically isomorphic to the one defined by $\mathcal{Q}_{\std}$.
\end{remark}

The reason we are working with two different presentations is to have the advantages of both. On the one hand, it is easier to work with $\mathcal{Q}_{\std}$ because the $2$-cells in the diagrams over $\mathcal{Q}_{\std}$ are always squares ($2$-cells bounded by $4$ edges) in contrast to $\mathcal{Q}$ where the $2$-cells are squares or triangles ($2$-cells bounded by $3$ edges). On the other hand, it will turn out that $\mathcal{Q}$ will allow us to get stronger results.

In the following, we will only write $\mathcal{Q}$ for definitions involving diagrams because diagrams over $\mathcal{Q}_{\std}$ are a special case of diagrams over $\mathcal{Q}$.

As $2$-cells in a diagram $D$ over $\mathcal{Q}$ are always squares and triangles, we may assume that the underlying $2$-complex of $D$, say $\bar{D}$ is obtained by identifying edges and vertices of unit squares $C = [0,1]^2$, edges of unit length $e = [0,1]$, and equilateral triangles with edges of length $1$. Hence, we may speak of the midpoint of an edge and the center of a triangle in $\bar{D}$. We are then able to introduce the following tool to study van Kampen diagrams over $\mathcal{Q}$.

\begin{definition}[Dual curve]
    Let $D$ be a diagram over $\mathcal{Q}$ and $\bar{D}$ its underlying $2$-complex. A \emph{dual curve of $\bar{D}$} is a minimal subset (with respect to inclusion) $\alpha \subset \bar{D}$ satisfying the following three conditions:
    \begin{enumerate}[label=(\roman*), font=\normalfont]
        \item For every edge $e \subset \bar{D}$, the intersection $\alpha \cap e$ is either empty or the midpoint of $e$ and there is an edge in $\bar{D}$ such that the intersection with $\alpha$ is non-empty.
        \item For every square $C \subset \bar{D}$, if $\alpha$ contains the midpoint of an edge of $C$ then it contains the shortest segment which links the midpoint to the midpoint of the opposite edge.
        \item For every triangle $T \subset \bar{D}$, if $\alpha$ contains the midpoint of an edge of $T$ then it contains the three shortest segments which link the center of $T$ to the midpoints of all its edges.
    \end{enumerate}
    The image of $\alpha$ under the embedding of $\bar{D}$ into $\mathbb{R}^2$ will be called a \emph{dual curve}.
    
    A dual curve (or some subset of it) \emph{crosses} a given edge or square or triangle or dual curve (or some subset of it), if the intersection of the dual curve with the edge or square or triangle or dual curve, respectively, is non-empty. The \emph{length} of a dual curve is the number of $2$-cells it crosses. An \emph{arc} of a dual curve $\gamma$ is a connected component of the complement (in $\gamma$) of all centers of triangles contained in $\gamma$.
\end{definition}

Although we defined dual curves for both the underlying $2$-complex and the embedded one, we will mostly work with the latter.

We now collect some basic facts about dual curves in a diagram $D$ over $\mathcal{Q}$. The proofs of the following three results are inspired by similar results for graph products of groups in an article by Genevois \cite[Lemma 2.7, Lemma 2.9, Corollary 2.10, Lemma 2.12]{genevois2019geometryvankampendiagrams}.

\begin{lemma}
    \label{lemedgescrossedbydualcurve}
    Let $D$ be a diagram over $\mathcal{Q}$. If two edges of $D$ are crossed by the same dual curve, then they are labeled (up to the exponent) by the same generator in $\mathcal{Q}$. If two edges of $D$ are crossed by the same arc, then they are labeled by the same generator in $\mathcal{Q}$.
\end{lemma}
\begin{proof}
    Let $e$ and $f$ be two edges of $D$ crossed by the same dual curve. Then there exists a sequence of edges 
    $$e_0 = e,e_1,\dots,e_{n-1},e_n = f$$
    such that, for every $0 \leq i \leq n - 1$, the edges $e_i$ and $e_{i+1}$ either are parallel in a common square or belong to a common triangle.
    
    So to prove the lemma, it suffices to note that two edges which belong to a common triangle are labeled (up to the exponent) by the same generator in $\mathcal{Q}$, and that two edges which are parallel in a common square are labeled by the same generator in $\mathcal{Q}$. But this observation follows directly from the definition of the relations of $\mathcal{Q}$.
\end{proof}

Lemma \ref{lemedgescrossedbydualcurve} justifies the following definition:

\begin{definition}[Label of a dual curve]
    \label{deflabelofadualcurve}
    Let $D$ be a diagram over $\mathcal{Q}$. The \emph{label of a dual curve} is the vertex $v$ of $\Gamma$ such that all the edges crossed by the dual curve are labeled by some (nonzero) power of the generator $v$. The \emph{label of an arc} of a dual curve is $v^n$ for $v \in V$ and $n \in \mathbb{N_+}$, where $v^n$ is the label of every edge crossed by the arc.
\end{definition}

\begin{lemma}
    \label{lemtransversedualcurves}
    Let $D$ be a diagram over $\mathcal{Q}$. If two dual curves of $D$ cross each other, then they are labeled by two adjacent vertices of $\Gamma$.
\end{lemma}
\begin{proof}
    Note that dual curves only cross in squares and that every square contains exactly one such crossing. Then it suffices to note that any two adjacent edges of a square of $D$ are labeled by adjacent vertices of $\Gamma$. This observation is clear from the definition of the relations of $\mathcal{Q}$.
\end{proof}

\begin{corollary}
    \label{cordualcurvesdontselfintersect}
    Let $D$ be a diagram over $\mathcal{Q}$. Then a dual curve of $D$ cannot self-intersect.
\end{corollary}

We can now state our first important result about the structure of dual curves in the special case of diagrams over $\mathcal{Q}_{\std}$.

\begin{corollary}
    \label{cordualcurvesintraags}
    Let $D$ be a diagram over $\mathcal{Q}$ such that the only $2$-cells in $D$ are squares. Then every dual curve in $D$ is (homeomorphic to) a circle or a segment. In particular, every dual curve in a diagram over $\mathcal{Q}_{\std}$ is a circle or a segment.
\end{corollary}
\begin{proof}
    This follows directly from the definition of dual curves and Corollary \ref{cordualcurvesdontselfintersect}.
\end{proof}

Now it makes sense to define the following:

\begin{definition}[Types of dual curves]
    If $\alpha$ is a dual curve in a diagram $D$ over $\mathcal{Q}$, and $\alpha$ is a circle or a segment, then $\alpha$ is called a \emph{circle-like dual curve} or a \emph{segment-like dual curve}, respectively.
\end{definition}

\begin{figure}[htbp]
    \centering
    \input{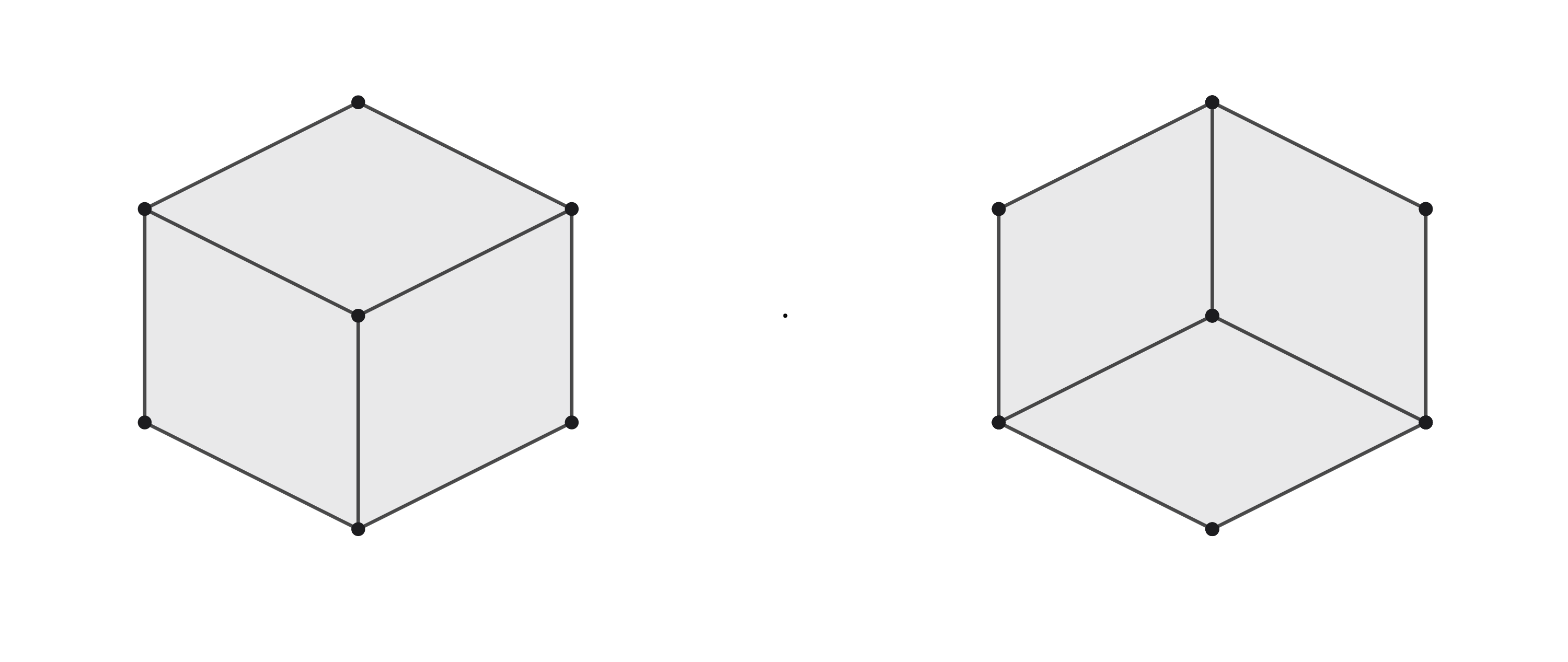}
    \input{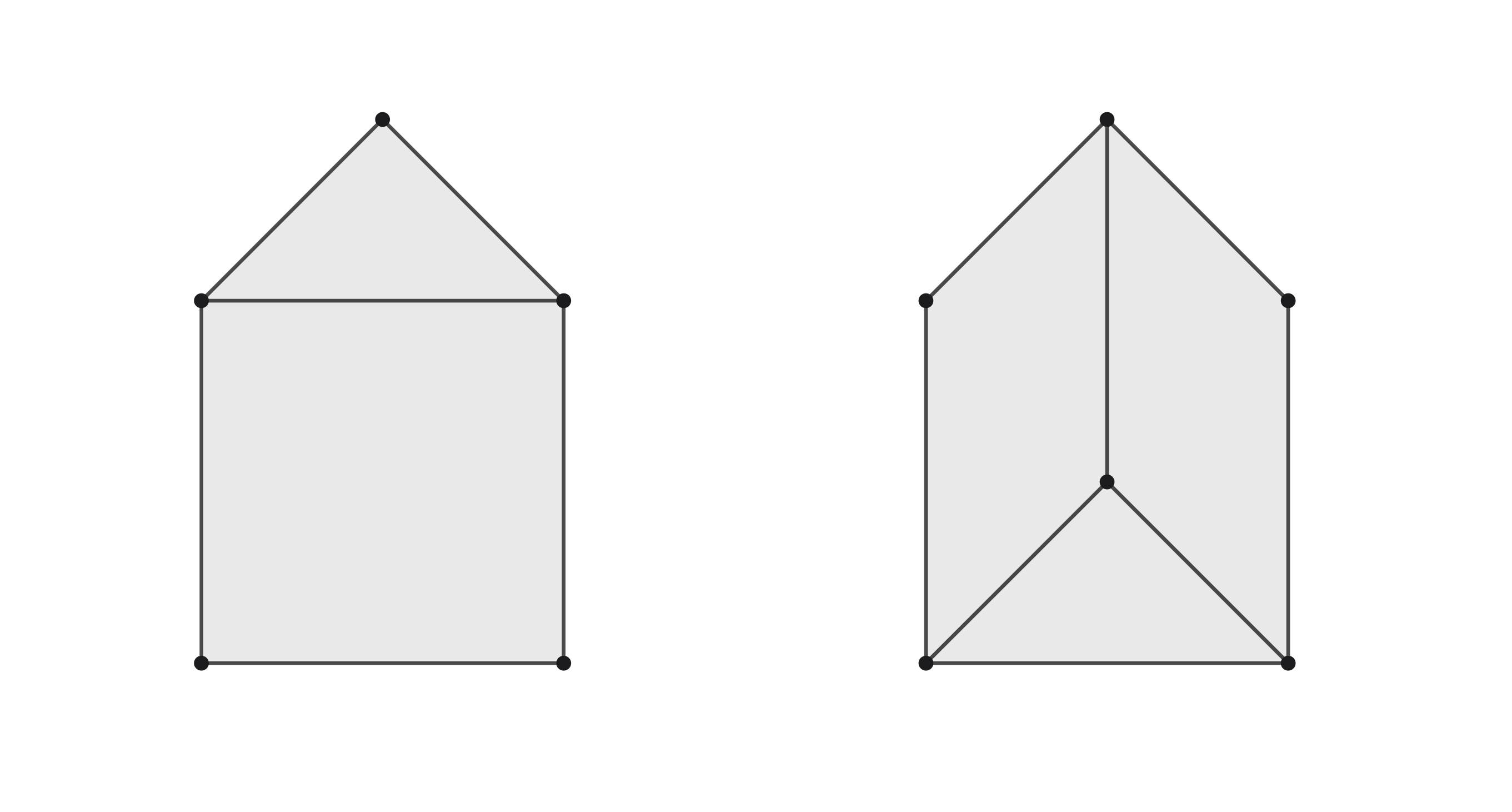}
    \input{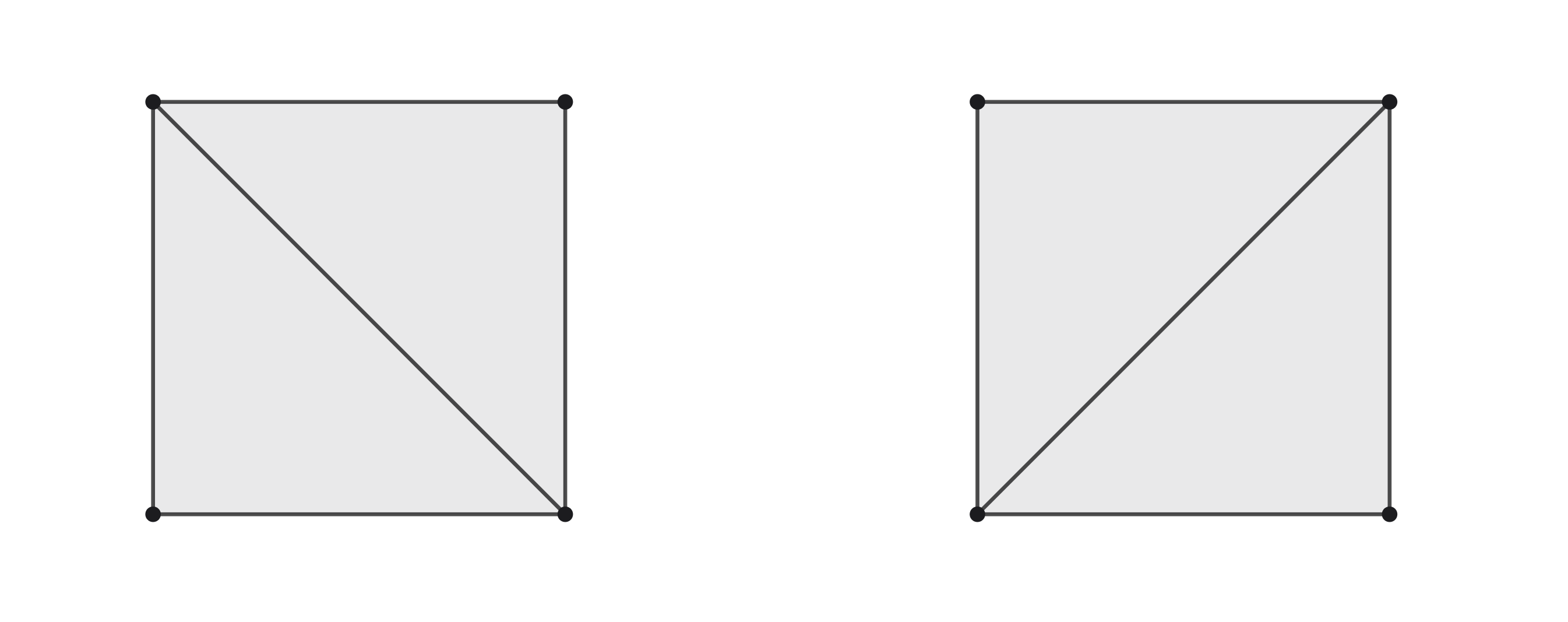}
    \input{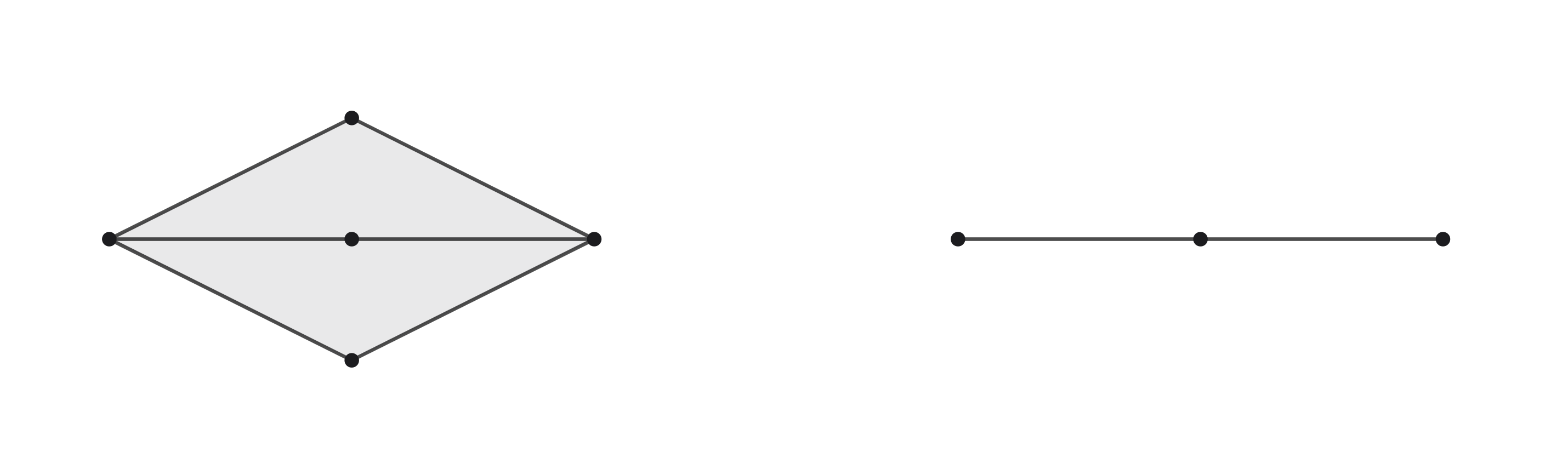}
    \input{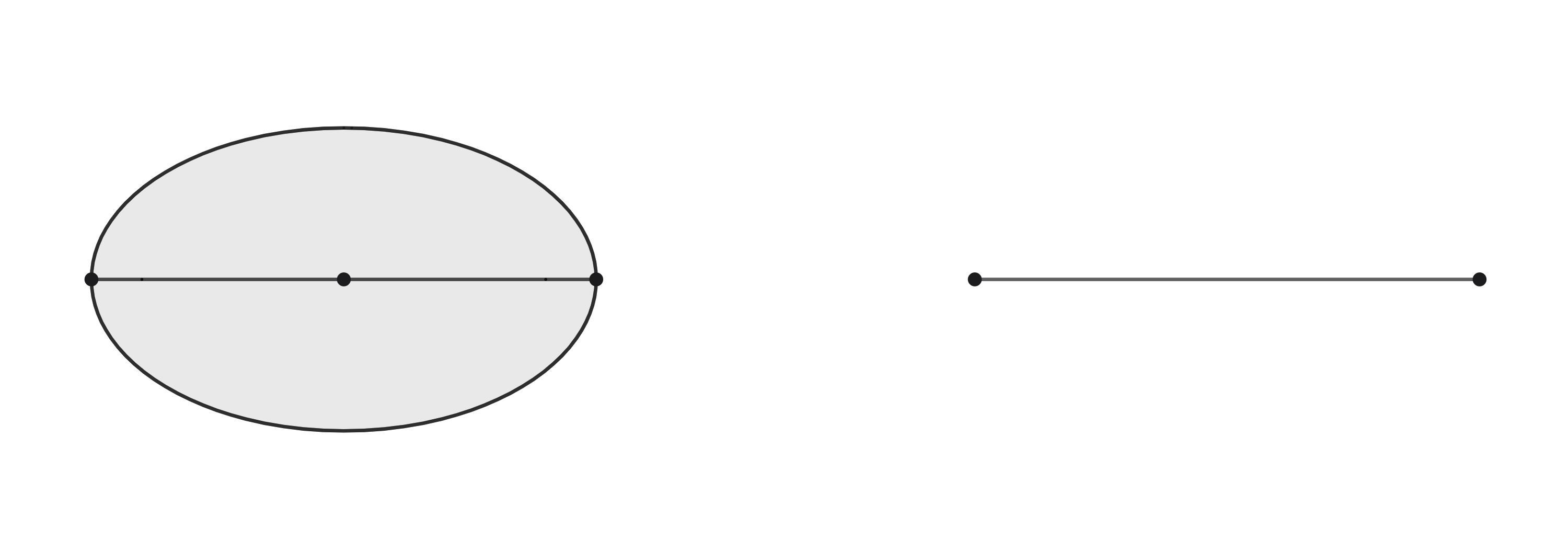}
    \caption{Five moves one can perform in a diagram over $\mathcal{Q}$. See Lemma \ref{lemmovesindiagrams} for a proof.}
    \label{fig:hexagonalpentagonaletcmoves}
\end{figure}

The next step in the study of van Kampen diagrams over $\mathcal{Q}$ and their dual curves is to introduce the moves displayed in Figure \ref{fig:hexagonalpentagonaletcmoves} that allow us to manipulate the diagrams without changing the boundary. Move (i) -- (iv) also appear in an article by Genevois in the context of graph products of groups \cite[Lemma 2.13]{genevois2019geometryvankampendiagrams}. Move (v) and the proof of the following lemma however, are novel.

\begin{lemma}
\label{lemmovesindiagrams}
    Let $D$ be a diagram over $\mathcal{Q}$. If $D$ contains a subdiagram $D'$ like on the left in Figure \ref{fig:hexagonalpentagonaletcmoves} (i), (ii), (iii), (iv), or (v), respectively, with any possible orientation and labeling (that defines a diagram) of the edges, then we can replace $D'$ by the diagram on the right in Figure \ref{fig:hexagonalpentagonaletcmoves} (i), (ii), (iii), (iv), or (v), respectively. In case (i)--(iii), we can also do this backwards.
    
    What we obtain from such a move is again a diagram over $\mathcal{Q}$. If we perform these moves on a van Kampen diagram, we obtain a van Kampen diagram with the same boundary label.
\end{lemma}
\begin{proof}
    It suffices to show that it is possible to perform the moves such that the boundary label of $D'$ is preserved, and that $D'$ being well-defined implies that the diagram after the move is also well-defined. All other statements follow directly. \\
    
    First, assume that $D$ contains a subdiagram $D'$ like in (i) on the left. Then one can first rotate $D'$ by 180 degrees around the vertex not on the boundary of $D'$, and then flip the orientation of every edge in $D'$ that is labeled by some power of the same generator $a \in V$, whenever the two edges that are labeled by some power of $a$ and lie on the boundary of $D'$ are not both oriented clockwise or anticlockwise. Indeed, after we perform these moves the edge labels as well as the orientations of the edges match the ones on the right, in particular the boundary label is preserved. Furthermore, every move changes a well-defined diagram in to a well-defined diagram, so the diagram on the right is well-defined. As these moves are invertible, we can also go from the right to the left by performing the sequence of moves backwards. \\
    
    Let $D$ contain a subdiagram $D'$ like in (ii) on the left. It is easy to see that the edges on the left are labeled such that $D'$ is a well-defined diagram (for some orientation of the edges) if and only if the ones on the right are. So, assume this is the case. Then what we have to show is that for every orientation of the edges on the left that gives a well-defined diagram there is an orientation of the edges on the right that also does that and such that the orientation of the boundary edges is the same, and vice versa. We will start with the forwards direction and see that this already implies the backwards direction.
    
    One can quickly check that if the three edge labels of a triangle are fixed, then there are only two possibilities to orient the edges, where one of them is the mirror image of the other.
    
    Note that the horizontal edges of the square on the left are both oriented to the right or both to the left if and only if the triangle on the right is oriented the same as on the left.
    Now if one of the vertical edges of the square on the left is oriented up and the other down, then this is also the case for exactly one of the squares on the right. Which square it is depends on whether $a$ or $b$ is (an) odd (power). We know that exactly one of them has to be odd, as $c$ has to be odd.
    
    If both of the edges of the square on the left are oriented up or down, there are two cases to consider. 
    Either there is an undirected edge between the vertex that generates $a$ and the vertex that generates $d$ in $\Gamma$ or there is a directed edge between them that ends at the vertex that generates $d$, then all the vertical edges on the right are oriented the same.
    If there is a directed edge between the vertex that generates $a$ and the vertex that generates $d$ that ends at $a$, then there are two cases to consider.
    If $a$ and $b$ are odd, the inner top edge points at the opposite direction of the other two edges labeled $d$. 
    If $a$ and $b$ are even, all edges labeled $d$ point at the same direction. Another case cannot happen, as $c$ must be even.
    
    One can check that we covered every possible case for the labels and orientations for the diagram on the left, as well as for the diagram on the right. This finishes the proof for (ii). \\
    
    Let $D$ contain a subdiagram $D'$ like in (iii) on the left. Note that not all three edges in a triangle can be oriented clockwise or counterclockwise. Hence, there is always an edge that is oriented counterclockwise when the others are oriented clockwise or vise-versa. Now assume it is the case that the edge that does not lie on the boundary is the one that is not oriented the same as the others. Then, the diagram on the left corresponds to the equation $ab = c = ed$. 
    This implies that $ad\mo = c d\mo b\mo = eb\mo$. This then corresponds to the diagram on the right, where the orientation of the inner edge depends on the sign of the exponent of $c d\mo b\mo$. The other cases follow up to a sign analogously. The backwards direction follows by exactly the same argument. \\
    
    If $D$ contains a subdiagram $D'$ like in (iv) on the left, then there is one observation to make: Note that as the labels of the edges of the two squares are the same and two edges of the squares are also equally oriented, one square corresponds to the inverse relation of the other square. This implies that one square is the mirror image of the other square, hence $D'$ can be collapsed to obtain the diagram on the right in Figure \ref{fig:hexagonalpentagonaletcmoves}. \\
    
    Let $D$ contain a subdiagram $D'$ like in (v) on the left. Here, the two edges that are not in the boundary determine the orientation and the label of both edges in the boundary. So, the two triangles have to be mirror images of each other. Thus, we can collapse the two triangles. This finishes the proof.
\end{proof}

\begin{definition}[Moves in diagrams over $\mathcal{Q}$]
    Let $D$ be a diagram over $\mathcal{Q}$. A move like in Figure \ref{fig:hexagonalpentagonaletcmoves} (i) is called a \emph{hexagonal move}. A move like in (ii) is called a \emph{pentagonal move}, in (iii) a \emph{flip}, in (iv) a \emph{square-reduction} and in (v) a \emph{triangle-reduction}.
\end{definition}

Van Kampen diagrams over $\mathcal{Q}$ such that the only $2$-cells in $D$ are squares, so for example, diagrams over $\mathcal{Q}_{\std}$, will play an important role in our investigations, thus, we state the following.

\begin{proposition}[{\cite[Lemma 2.2]{wisestructureofgroupswithquasiconvexhierarchy}}]
    \label{propminimaldiagrams}
    Let $D$ be a van Kampen diagram over $\mathcal{Q}$ such that the only $2$-cells in $D$ are squares. If $D$ contains two dual curves that cross twice or a circle-like dual curve, then there is a van Kampen diagram $D'$ that differs from $D$ by a finite sequence of hexagonal moves and square reductions such that:
    \begin{enumerate}[label=(\roman*), font=\normalfont]
        \item $D$ and $D'$ have the same boundary label,
        \item $\Area(D') \leq \Area(D) - 2$, and
        \item pairs of edges in the boundary of $D'$ that are crossed by a common dual curve of $D'$ are precisely the pairs of edges in the boundary of $D$ that are crossed by a common dual curve of $D$.
    \end{enumerate}
\end{proposition}

\begin{corollary}[{\cite[Corollary 2.3]{wisestructureofgroupswithquasiconvexhierarchy}}]
    \label{corminimaldiagrams}
    If $D$ is a van Kampen diagram over $\mathcal{Q}$ that contains only squares as $2$-cells, and has minimal area among all such diagrams with the same boundary as $D$, then $D$ cannot contain a circle-like dual curve or two dual curves that intersect twice.
\end{corollary}
\begin{proof}
    The statement follows immediately from Proposition \ref{propminimaldiagrams}.
\end{proof}

%%%%%%%%%%%%%%%%%%%%%%%%%%%%%%%%%%%%%%%%%%%%%%%%%%%%%%%%%

\subsection{Words}

We now want to focus on words and normal forms in T-RAAGs. The central notion being the one of a \emph{reduced word}. Similarly to the previous section, where we considered diagrams over two different presentations, we now want to consider two kinds of words: Words over $(V^\pm)^*$ and words over the set of powers of the generators. The former will be called words over \emph{letters} and the latter will be called words over \emph{syllables}.
We start with words over $(V^\pm)^*$.

\begin{notation}
    For $v \in V$ we write $\langle v \rangle$ for the set $\{v^a \, | \, a \in \mathbb{Z}_{\neq 0}\}$.
\end{notation}

\begin{definition}[Star of a vertex]
     Let $v \in V$ and $A \subset V$.
     \begin{enumerate}[label=(\roman*), font=\normalfont]
        \item We define 
        $$
        \St(v) = \left\{u \in V \,|\, \{u,v\} \in E\right\} \cup \{ v\} \quad \text{and} \quad \St(A) = \bigcap_{v\in A} \St(v).
        $$ 
        \item Let further $S_v = \bigcup_{v \in \St(v)} \langle v \rangle$ and $S_A = \bigcup_{v \in \St(A)} \langle v \rangle$.
     \end{enumerate}
\end{definition}

\begin{definition}[Words over $V^\pm$]
    Any $g \in T(\Gamma)$ can be represented by a word over $V^\pm$: 
    $$
    g =_{T(\Gamma)} v_1 \dots v_n \in (V^\pm)^*
    $$
    Each $v_i \in V^\pm$ is called a \emph{letter}. The number of letters in the word $w = v_1 \dots v_n$ is called the \emph{word length} and is denoted by $l(w)$.
    \begin{enumerate}[label=(\roman*), font=\normalfont]
        \item We define the \emph{support} of $w$ as 
        $$
        \supp(w) = \{v \in V \, | \, \text{ there is an }i \in \{1,\dots,n\} \text{ such that }v_i = v^\epsilon \text{ for an } \epsilon \in \{-1,1\}\}.
        $$ 
        \item For $1 \leq i < j \leq n$, letters $v_i$ and $v_j$ \emph{can be joined} if 
        \begin{enumerate}[label=(\alph*), font=\normalfont]
            \item we have $\{u_i\} = \supp(v_i) = \supp(v_j) = \{u_j\}$ for $u_i = u_j \in V$, and
            \item for every $k \in \{i + 1, \dots ,j - 1\}$ we have $u_k \in \St(u_i)$, and
            \item the cardinality of 
            $$
            \{k \; | \; k \in \{i+1,...,j-1\}, \; \{u_k,u_i\} \in D, \text{ and } o( \{u_k,u_i\}) = u_i \}
            $$ 
            is even if $v_i = v_j \mo$ and odd if $v_i = v_j$.
        \end{enumerate}
        \item The word $w$ is \emph{reduced} if it is empty or if %$v_i \neq 1$ for all $1 \leq i \leq n$ and 
        no two letters in $w$ can be joined.
    \end{enumerate}
\end{definition}

But we do not only want to consider words over $V^\pm$ but sometimes we want to combine generators to obtain words over \emph{syllables}:

\begin{definition}[Words over $S$]
    \label{defsyllables}
    Any element $g \in T(\Gamma)$ can be represented by a word over $S := \bigcup_{v\in V} \langle v \rangle$: 
    $$
    g =_{T(\Gamma)} w_1 \dots w_n \in S^*
    $$ 
    where each $w_i = v_i^{a_i}\in \langle v_i \rangle$ for some $v_i \in V$, $a_i \in \mathbb{Z}_{\neq 0}$.
    Each $w_i \in S$ is called \emph{syllable}. The number of syllables in the word $w = v_1 \dots v_n$ is called the \emph{syllable length} and is denoted by $\lambda(w)$.
    \begin{enumerate}[label=(\roman*), font=\normalfont]
        \item We define the \emph{support} of $w$ as 
        $$
        \supp(w) = \{v \in V \, | \, \text{ there is an }i \in \{1,\dots,n\} \text{ such that }w_i = v^a \text{ for an }a \in \mathbb{Z}_{\neq 0}\}.
        $$ 
        \item For $1 \leq i < j \leq n$, syllables $w_i$ and $w_j$ \emph{can be joined} if $\supp(w_i) = \supp(w_j)$ and for every $k \in \{i + 1, \dots ,j - 1\}$ we have $\supp(w_k) \subset \St(\supp(w_i))$.
        \item The word $w = w_1 \dots w_n \in S^*$ is \emph{reduced} if it is empty or if no two syllables in $w$ can be joined.
    \end{enumerate}
\end{definition}

We now want to define a function that keeps track of changing powers of generators in a word, when syllables shuffle past each other, i.e. when we apply commutation relations $a^nb^m~=_{T(\Gamma)}~b^ma^n$ or Klein relations $a^nb^m =_{T(\Gamma)} b^ma^{(-1)^mn}$ for $a,b \in V$ and $n,m \in \mathbb{Z}_{\neq 0}$. This function has first been defined in an article by Foniqi and Crowe \cite[Definition 2.19]{crowe2025conjugacyproblemtraags}.

\begin{definition}[The function $\varphi_u$]
    \label{defphitraags}
    Let $v \in V$.
    \begin{enumerate}[label=(\roman*), font=\normalfont]
        \item Define $\varphi_v: \St(v)^{\pm 1} \rightarrow \St(v)^{\pm 1}$, such that for $x \in \St(v)$ and $\epsilon \in \{-1,1\}$, we map 
        $$ x^\epsilon \mapsto
        \begin{cases}
            x^\epsilon & \text{if } x = v, \text{ or } [v,x] \in E, \text{ or } [v,x \rangle \in E \\
            x^{-\epsilon} & \text{if } [x,v \rangle \in E.
        \end{cases}$$
        Moreover, define $\varphi_{v \mo} := \varphi_v$.
        \item If $w = x^a = (x^{\epsilon})^{|a|} \in \langle x \rangle$ for $x \in \St(v)$, $a \in \mathbb{Z}_{\neq 0}$ and $\epsilon \in \{-1,1\}$, we define 
        $$
        \varphi_{v} = \varphi_{v^{-1}} : \langle x \rangle \rightarrow \langle x \rangle, \quad w \mapsto (\varphi_{v}(x^\epsilon))^{|a|}.
        $$
        Further, if $w = w_1 \dots w_n \in S_v^*$, we define $$\varphi_{v} = \varphi_{v^{-1}} : S_v^* \rightarrow S_v^*, \quad w \mapsto \varphi_{v}(w_1) \dots \varphi_{v}(w_n).$$
        \item If now $u = v^a = (v^\epsilon)^{|a|} \in \langle v \rangle$ for $a \in \mathbb{Z}_{\neq 0}$ and $\epsilon \in \{-1, 1\}$, we define 
        $$
        \varphi_u: S_v^* \rightarrow S_v^*, \quad w \mapsto \underbrace{(\varphi_{v^\epsilon} \circ \dots \circ \varphi_{v^\epsilon})}_{|a| \text{ times}} (w) .
        $$
        Finally, if $u = v_1 \dots v_n \in S^*$, and $S_{\supp(u)} \neq \emptyset$, we define 
        $$
        \varphi_u: S_{\supp(u)}^* \rightarrow S_{\supp(u)}^*, \quad w \mapsto (\varphi_{v_1} \circ \dots \circ \varphi_{v_n})(w).
        $$
        \item For words $u,w \in S^*$, we say $\varphi_{u}(w)$ \emph{is defined} if $w \in S_{\supp(u)}^*$.
    \end{enumerate}
\end{definition}

\begin{remark}
    The condition $w \in S_{\supp(u)}^*$ is equivalent to: For all pairs $(s,t)$ such that $s \in \supp(u)$ and $t \in \supp(w)$, one has $\{s,t\} \in E$ or $s=t$. As this condition is symmetric, it is also equivalent to $u \in S_{\supp(w)}^*$, hence $\varphi_{u}(w)$ is defined if and only if $\varphi_{w}(u)$ is.
\end{remark}

\begin{remark}
    \label{remphiforwordsovervpm}
    If we identify $v^1 \in S$ with $v \in V^\pm$ and $v^{-1} \in S$ with $v^{-1} \in V^\pm$, we see that $V^\pm \subset S$. Via this inclusion, we can view every word over $V^\pm$ as a word over $S$. In other words, each word over $V^\pm$ can be seen as a word over $S$ in which each syllable consists of only one generator or its inverse.
    
    In particular, $\varphi$ for words over letters can be seen as a special case of $\varphi$ for words over syllables. We will use this, but not write down the definition of $\varphi$ again. In particular, the next lemma also holds for words over $V^\pm$.
\end{remark}

\begin{lemma}
\label{lemvarphidoesitsjob}
    Let $u,v \in S^*$ be words such that $\varphi_{u}(v)$ and $\varphi_{v}(u)$ are defined. Then 
    $$
    uv =_{T(\Gamma)} \varphi_{u}(v) \varphi_{v}(u).
    $$
\end{lemma}
\begin{proof}
    For $u,v \in V$ we consider the following cases, all of them following from the first case in Definition \ref{defphitraags}:
    If $[u,v] \in E$, then 
    $
    vu =_{T(\Gamma)} uv = \varphi_v(u)\varphi_u(v).
    $ 
    Similarly, if $[u,v \rangle \in E$, then 
    $
    vu =_{T(\Gamma)} u \mo v = \varphi_v(u)\varphi_u(v).
    $
    Further, if $[v,u\rangle \in E$, then 
    $
    vu =_{T(\Gamma)} uv\mo = \varphi_v(u)\varphi_u(v).
    $ 
    Lastly, if $v=u$ we have 
    $
    uv = u u = \varphi_u(v) \varphi_v(u).
    $ 
    If $u,v \in V^\pm$, the statement follows analogously, because the identity $uv =_{T(\Gamma)} vu \mo$ is equivalent to $uv\mo =_{T(\Gamma)} v\mo u\mo$ and to $u \mo v =_{T(\Gamma)} v u $ and to $u \mo v \mo =_{T(\Gamma)} v\mo u$.
    
    Let now $u = a^n \in \langle a \rangle$ and $v = b^m \in \langle b \rangle$ for $a,b \in V$, and $n,m \in \mathbb{Z}_{\neq 0}$. We proceed by induction on $|n|+|m|$. Assume without loss of generality that $n > 1$. We then have 
    \begin{equation*}
    \begin{split}
        a^n b^m &= a a^{n-1} b^m \\ 
        &=_{T(\Gamma)} a \varphi_{a^{n-1}}(b^m) \varphi_{b^m}(a^{n-1}) \\
        &=_{T(\Gamma)} \varphi_{a}(\varphi_{a^{n-1}}(b^m)) \varphi_{\varphi_{a^{n-1}}(b^m)}(a) \varphi_{b^m}(a^{n-1}) \\
        &= \varphi_{a^n}(b^m) \varphi_{b^m}(a) \varphi_{b^m}(a^{n-1}) \\
        &= \varphi_{a^n}(b^m) \varphi_{b^m}(a^n). \\
    \end{split}
    \end{equation*}
    In the second and third equations we used the induction hypothesis. In the fourth and fifth equations we used the definition of $\varphi$ and the fact that $\varphi_v = \varphi_{v \mo}$ for any $v \in V$. The case where a word contains more than one syllable follows analogously, but one has to use the induction step that we already did as base case.
\end{proof}

\begin{remark}
    \label{rempropertiesofphi}
    Note that for words $w_1 \dots w_n$, $v_1 \dots v_m, u_1 \dots u_k \in S^*$ such that the expressions below are defined and for $\sigma \in \Sym(n)$, $\varphi$ has the following properties:
    \begin{enumerate}[label=(\roman*), font=\normalfont]
        \item $\varphi_{\varphi_{u_1 \dots u_k}(w_1 \dots w_n)}(v_1 \dots v_m) = \varphi_{w_1 \dots w_n}(v_1 \dots v_m)$
        \item $\varphi_{w_1 \dots w_n}^2(v_1 \dots v_m) = v_1 \dots v_m$
        \item $\varphi_{w_1 \dots w_n}(v_1 \dots v_m) =\varphi_{w_{\sigma(1)} \dots w_{\sigma(n)}}(v_1 \dots v_m)$
    \end{enumerate}
\end{remark}

\begin{definition}[Shuffling of syllables]
    We define $\cong$ to be the equivalence on words over $S$ generated by 
    $$
    w_1\dots w_{i-1} w_i w_{i+1} w_{i+2} \dots w_r \cong w_1 \dots w_{i-1} \varphi_{w_i}(w_{i+1}) \varphi_{w_{i+1}}(w_i) w_{i+2} \dots w_r
    $$
    whenever $\varphi_{w_i}(w_{i+1})$ and $\varphi_{w_{i+1}}(w_i)$ are defined. We call this relation \emph{shuffling of syllables}. 
    The same relation but on words over $V^\pm$ (see Remark \ref{remphiforwordsovervpm}) is called \emph{shuffling of letters}.
\end{definition}

\section{Word problem} \label{subsec1.2}
In this section, we study the word problem in T-RAAGs. We therefore first consider words over $V^\pm$ and then words over $S$, obtaining slightly different results.

\subsection{\texorpdfstring{A solution to the word problem using $\mathcal{Q}_{\std}$}{A solution to the word problem using Qstd}}

As we already mentioned, we want to use the structure of van Kampen diagrams over $\mathcal{Q}_{\std}$ and their dual curves to solve the word problem. We already know from Corollary \ref{cordualcurvesintraags}, that these dual curves are either circle-like or segment-like. Now, we want to describe the segment-like dual curves in a special case even more precisely. The following Lemma is inspired by a similar result for graph products of groups by Genevois \cite[Claim 3.6]{genevois2019geometryvankampendiagrams}.

\begin{figure}[htbp]
    \centering
    \vspace{-0.5cm}
    \input{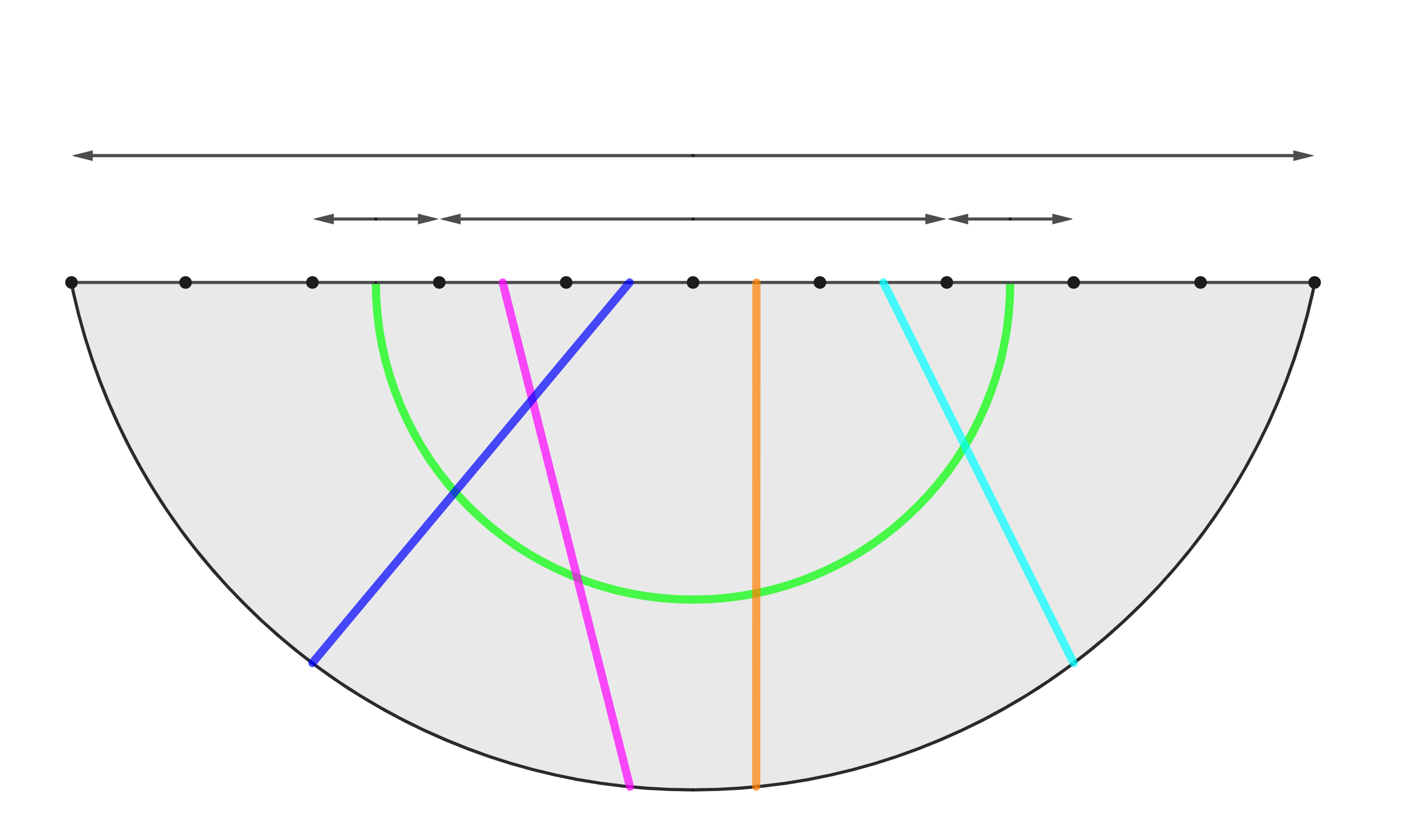}
    \caption{A dual curve $\gamma$ is intersecting the boundary of $D$ twice as in the proof of Lemma \ref{lemreducedwordsovervindiagrams}.}
    \label{fig:dualcurvesintersectingtheboundarytwice}
\end{figure}

\begin{lemma}
    \label{lemreducedwordsovervindiagrams}
    Let $D$ be a van Kampen diagram over $\mathcal{Q}_{\std}$. Let $\sigma$ be a subpath of the boundary cycle of $D$, labeled by a reduced word. Then any dual curve of $D$ intersects $\sigma$ at most once.
\end{lemma}
\begin{proof}
    Our argument is illustrated by Figure \ref{fig:dualcurvesintersectingtheboundarytwice}. Let $\sigma$ be a subpath of the boundary cycle of $D$, and let $v_1 \dots v_m \in (V^\pm)^*$ denote the subword of the boundary label that labels $\sigma$. We want to see that if there is a dual curve that intersects $\sigma$ twice, then $v_1 \dots v_m$ is not reduced.
    
    So assume that there exists a dual curve $\gamma$ of $D$ intersecting $\sigma$ twice, and let $e,f$ in $\sigma$ be the two edges crossed by $\gamma$ such that the minimal (with respect to its length) subpath $\xi$ of $\sigma$ that contains $e$ and $f$ contains a minimal number of edges among all such subpaths in $D$. For every $1 \leq k \leq m$ let $\supp(v_k) = \{u_k\}$ for some $u_k \in V$ and let $1 \leq i < j \leq m$ denote the indices such that $u_i$ and $u_j$ label $e$ and $f$, respectively. Note that the subpath $\xi$ of $\sigma$ is labeled by $v_{i+1} \dots v_{j-1}$, and that $u_i = u_j$ according to Lemma \ref{lemedgescrossedbydualcurve}.
    
    Because any dual curve of $D$ which intersects the boundary has to be a segment-like dual curve according to Corollary \ref{cordualcurvesintraags} and because no dual curve of $D$ intersects $\xi$ twice by minimality, it follows that any dual curve of $D$ intersecting $\xi$ has to cross $\gamma$. We deduce from Lemma \ref{lemtransversedualcurves} that $u_k$ is adjacent to $u_i = u_j$ in $\Gamma$ for every $i < k < j$.
    
    First, assume that $e$ and $f$ are oriented in the same direction, so $v_i = v_j$. As each crossing of $\gamma$ with any dual curve that intersects $\xi$ corresponds to shuffling $v_i$ past one of the letters $v_{i+1}, \dots , v_{j-1}$, we get that $\varphi_{v_{i+1} \dots v_{j-1}}(v_i) = v_i ^{-1} = v_j^{-1}$. Here we also use the fact that dual curves that intersect $\gamma$ but do not cross any edge in $\xi$ have to intersect $\gamma$ an even number of times, hence do not change $\varphi_{v_{i+1} \dots v_{j-1}}(v_i)$, and that dual curves that intersect $\gamma$ and also some edge in $\xi$, cross $\gamma$ an odd number of times. Thus, $v_i$ and $v_j$ can be joined.
    
    If we assume that $e$ and $f$ are oriented in the opposite direction, we have $v_i = v_j^{-1}$. But again the crossings of $\gamma$ with the dual curves crossing $\xi$ correspond to shuffling $v_i$ past every $v_{i+1}, \dots, v_{j-1}$ but this time we obtain $\varphi_{v_{i+1} \dots v_{j-1}}(v_i) = v_i = v_j^{-1}$. Hence, $v_i$ and $v_j$ can be joined.
    
    Thus, we have proved that the word $v_1 \dots v_m$ that labels $\sigma$ is not reduced.
\end{proof}

We can now prove Theorem \ref{theoremalphaA} from the introduction. It is inspired by a similar result for graph products of groups by Genevois \cite[Theorem 3.2]{genevois2019geometryvankampendiagrams}.

\begin{figure}[htbp]
    \centering
    \input{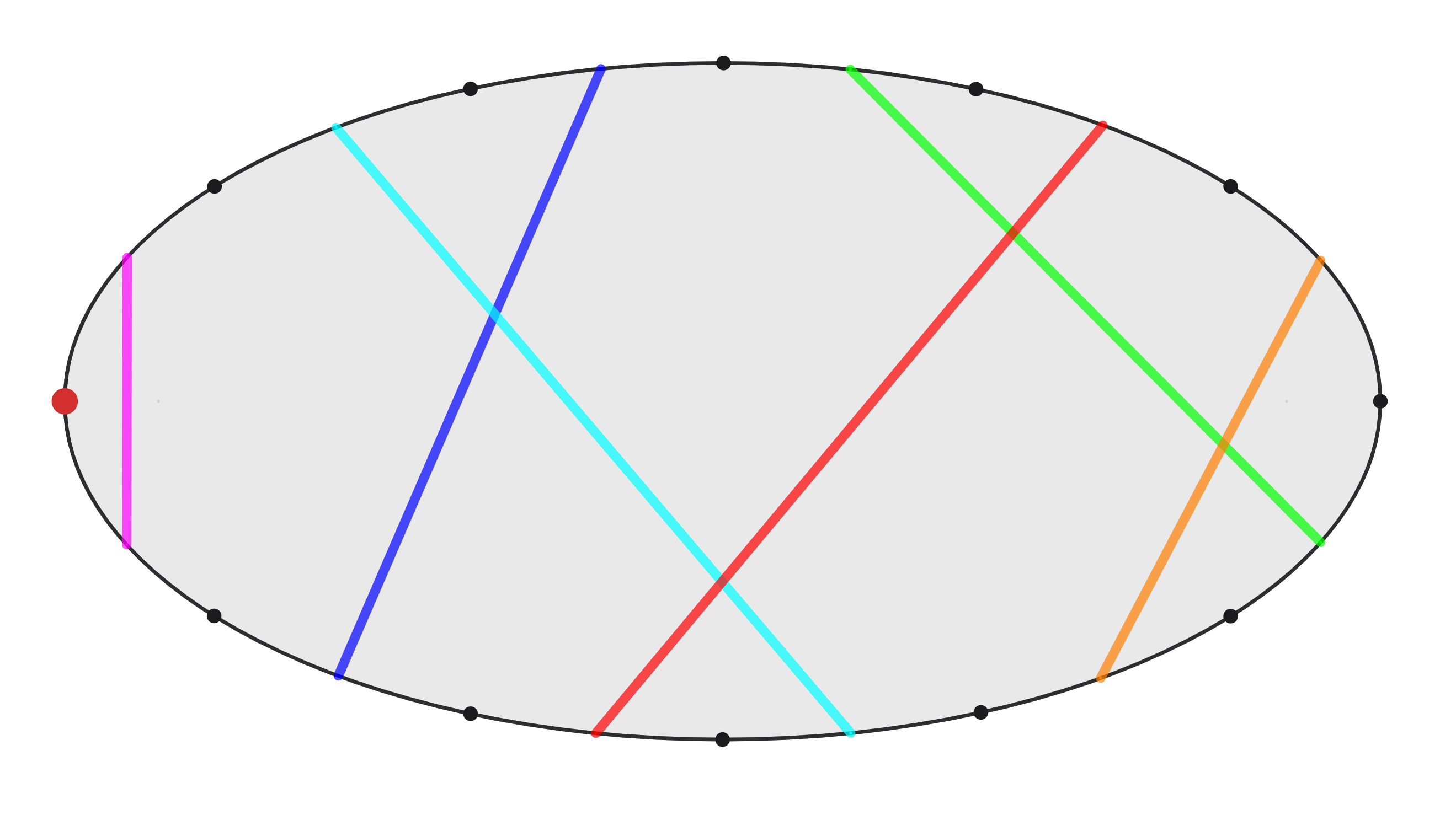}
    \caption{Six dual curves in a van Kampen diagram $D$ that realizes that $u = u_1 \dots u_6 = _{T(\Gamma)} u_1 \varphi_{u_2}(u_3) \varphi_{u_4 u_2}(u_5) \varphi_{u_3 u_5}(u_2) \varphi_{u_4}(u_6) \varphi_{u_5 u_6}(u_4) = v$ as in the proof of Theorem \ref{thmreducedwordsintraagsgeneratorshuffle}. The numbers $(1)$ to $(4)$ give one possible order of the crossings.}
    \label{fig:lettershuffleinvankampendiagrams}
\end{figure}

\begin{theorem}
\label{thmreducedminimalwordlength}
    Let $w \in (V^\pm)^*$ be a word representing $g \in T(\Gamma)$. Then $w$ is reduced if and only if it has minimal word length among all words representing $g$.
\end{theorem}
\begin{proof}
    Let $w = v_1 \dots v_n$ be of length $n \geq 1$. Assume that $w$ is not reduced. Then there exist $1 \leq i < j \leq n$ such that $v_i$ and $v_j$ can be joined, so $w$ can be shortened as 
    $$
    v_1 \dots v_{i-1}\varphi_{v_j}(v_{i+1}) \dots \varphi_{v_j}(v_{j-1}) v_{j+1} \dots v_n.
    $$ 
    Thus, a word which is not reduced does not have minimal length, or equivalently, a word of minimal length must be reduced.
    
    Now, let us assume that $w$ is reduced. Fix a word $u$ of minimal length representing $g$ in $T(\Gamma)$. By Proposition \ref{propvankampendiagramifftrivial}, there exists a van Kampen diagram $D$ whose boundary is labeled by $uw \mo$. Note that the word $u$ is also reduced according to the previous paragraph. Therefore, it follows from Lemma \ref{lemreducedwordsovervindiagrams} and Corollary \ref{corminimaldiagrams} that we may assume that any dual curve of $D$ is segment-like and crosses precisely two edges of the boundary of $D$ corresponding to two letters in $u$ and $w \mo$, respectively. Consequently, the map which associates to a letter $s$ of $u$ the letter $r$ of $w \mo$ such that the vertices in $\supp(r)$ and $\supp(s)$, respectively, label two edges of the boundary of $D$ crossed by the same dual curve, defines a bijection from the set of letters of $u$ to the set of letters of $w \mo$. Therefore, the words $u$ and $w$ have the same length, which implies that $w$ must have minimal length. For an illustration of this argument see Figure \ref{fig:lettershuffleinvankampendiagrams}.
\end{proof}

\begin{corollary}
\label{corwordproblemintraagsoverv}
    The word problem for T-RAAGs is solvable.
\end{corollary}
\begin{proof}
    Let $w = v_1 \dots v_n \in (V^\pm)^*$ be a word representing $g \in T(\Gamma)$. Iteratively, join two letters that can be joined and freely reduce. As each of these steps reduces the word length by $2$, the process terminates at some point. We obtain a reduced word $w'$ representing $g$. It follows from Theorem \ref{thmreducedminimalwordlength}, that $l(w') = 0$ if and only if $g =_{T(\Gamma)} 1$.
\end{proof}

We can also extend the idea of Theorem \ref{thmreducedminimalwordlength} to obtain the following, which is partially inspired by a similar result for graph products of groups by Genevois \cite[Corollary 3.9]{genevois2019geometryvankampendiagrams}.

\begin{theorem}[Normal form for words over $V^\pm$]
\label{thmreducedwordsintraagsgeneratorshuffle}
    Every element $g \in T(\Gamma)$ can be represented by a reduced word $w~=~v_1 \dots v_n \in (V^\pm)^*$. Moreover, if there exist two reduced words $u,v \in (V^\pm)^*$ representing $g$, we can obtain one word from the other via a finite sequence of letter shuffling. In particular, $l(u)=l(v)$.
\end{theorem}
\begin{proof}
    The first assertion is clear. Now, since $uv \mo=_{T(\Gamma)} 1$, there exists a van Kampen diagram $D$ with boundary label $uv\mo$. Let $\sigma_1$ and $\sigma_2$ denote the two subpaths of the boundary labeled by $u$ and $v\mo$, respectively. As a consequence of Lemma \ref{lemreducedwordsovervindiagrams}, a dual curve of $D$ cannot intersect $\sigma_1$ or $\sigma_2$ twice. Further, it follows from Corollary \ref{corminimaldiagrams} that we may assume that there are no circles in $D$, so that any dual curve of $D$ crosses exactly two edges of the boundary of $D$ corresponding to two letters of $u$ and $v \mo$, respectively.
    
    If no dual curves are crossing, then the area of the van Kampen diagram is $0$, so $u = v$ and we are done. Thus, assume there is at least one crossing.
    
    We now want to order all crossings, hence all squares in $D$, such that the sequence of crossings corresponds to a sequence of letter shuffles in $u$ that results in $v$. See Figure \ref{fig:lettershuffleinvankampendiagrams} for an illustration.
    
    We start by picking a crossing, hence a square, such that two adjacent edges of the square lie in $\sigma_1$, so they correspond to two consecutive letters $u_i$, $u_{i+1}$ of $u = u_1 \dots u_i u_{i+1} \dots u_m$.
      \begin{claim}
      \label{claimsuchasquarealwaysexists}
          Such a square always exists.
      \end{claim}
      Consider a crossing of two dual curves $\alpha_1$ and $\alpha_2$. If they do not satisfy the desired property, there are, say $k \in \mathbb{N}_+$ edges in $\sigma_1$ that lie between the two edges in $\sigma_1$ that are crossed by $\alpha_1$ and $\alpha_2$. Now each of these edges corresponds to a dual curve that has to cross either $\alpha_1$ or $\alpha_2$. By switching to one of these dual curves and either $\alpha_1$ or $\alpha_2$, the number $k$ always strictly decreases, so at some point we reach the desired square. \\
      
      Now consider the subdiagram $D'$ of $D$ that is exactly the same as $D$ but where the chosen square (i.e., the $2$-cell, together with the two edges and one vertex in the boundary of $D$) is removed. Then $D'$ is a van Kampen diagram with boundary label $u_1 \dots u_{i-1} \varphi_{u_{i}}(u_{i+1}) \varphi_{u_{i+1}}(u_i) u_{i+2} \dots u_m$ and maintains the property about the dual curves from above. Hence, we can iterate this procedure, until $D'$ has area $0$. We obtain the sequence of crossings we searched for. 
\end{proof}

\begin{example}
\label{exreducingwordsandcomparingthem}
    Consider the T-RAAG based on the mixed graph in Figure \ref{fig:conrete example 1} on the left and the words $w_1 = aabaac\mo c\mo f b\mo$ and $w_2 =d d\mo c \mo d c\mo d\mo b f b \mo$ over $V^\pm$.
    
    \begin{figure}[htbp]
        \centering
        \begin{tikzpicture}
            \node[text width=2cm, anchor=west, right] at (-1.5,0)
            {$\Gamma =$};
            \draw (0,0) -- (1,0.25);
            \draw (0,0) -- (2,-0.5);
            \draw (2,-0.5) -- (4,0);
            \draw (2,-0.5) -- (4,-1);
            \draw [-{Stealth[length=2mm]}] (2,0.5) -- (0.9,0.225  );
            \filldraw (0,0) circle (2pt) node[anchor=south]{$b$};
            \filldraw (2,0.5) circle (2pt) node[anchor=south]{$a$};
            \filldraw (2,-0.5) circle (2pt) node[anchor=south]{$c$};
            \filldraw (4,0) circle (2pt) node[anchor=south]{$e$};
            \filldraw (4,-1) circle (2pt) node[anchor=south]{$d$};
            \filldraw (4,1) circle (2pt) node[anchor=south]{$f$};
        \end{tikzpicture}
        \hspace{0.5cm}
        \input{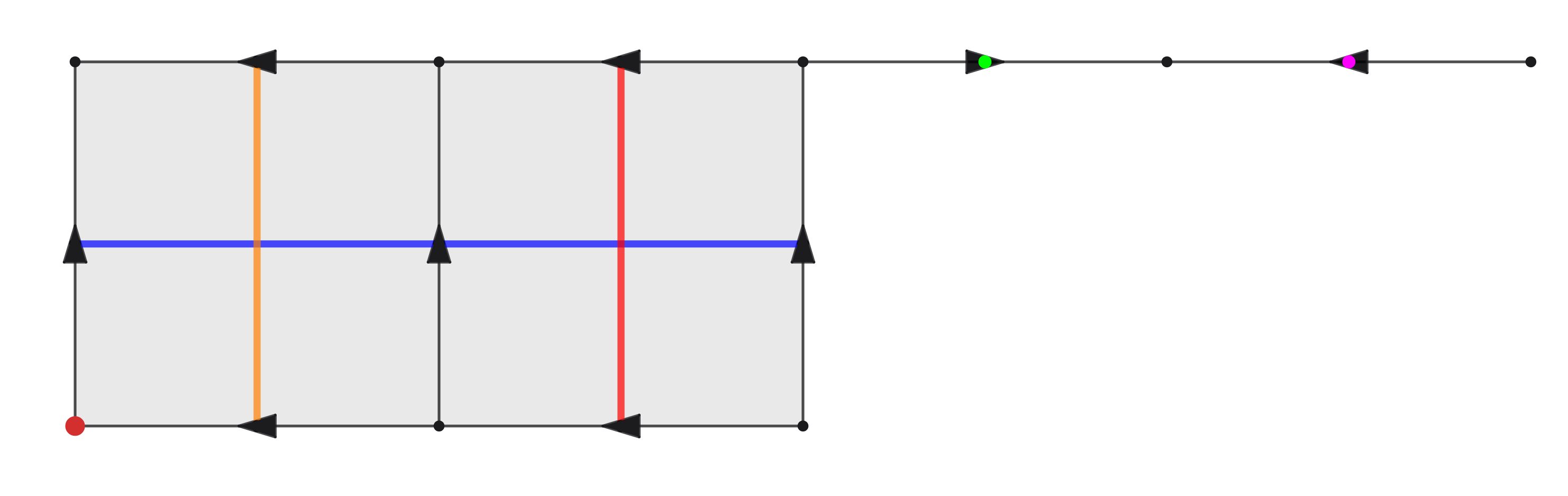}
%       \vspace{0cm}
        \caption{The mixed graph $\Gamma$ and a van Kampen diagram realizing that $b c\mo c\mo f b \mo =_{T(\Gamma)} c\mo c\mo b f b\mo$. Note the green and the pink dual curve that do not cross any $2$-cell.}
        \label{fig:conrete example 1}
    \end{figure}
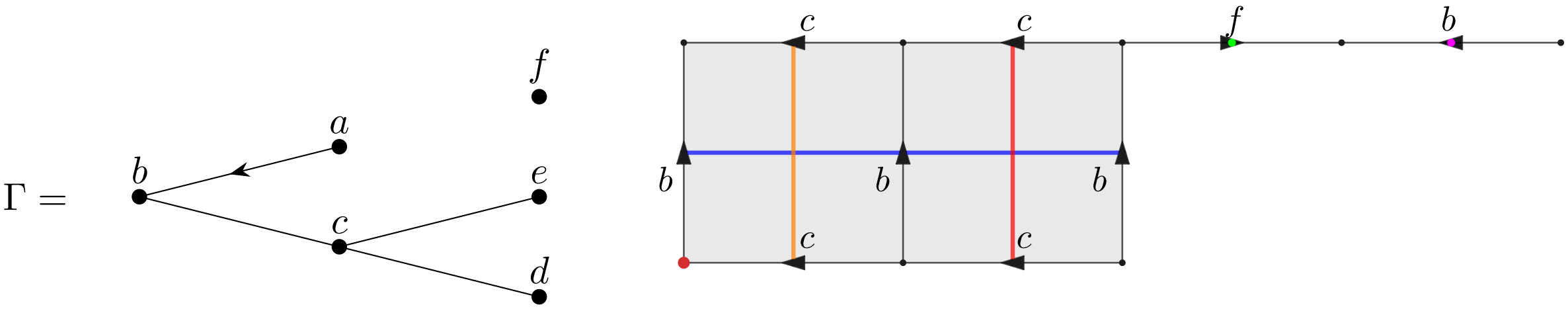
    To check whether the words represent the same element, we first join all the letters of $w_1$ that can be joined and delete the resulting subwords consisting of a letter and its inverse: 
    \begin{equation*}
        \begin{split}
            w_1 &= a \underline{ab} aac\mo c\mo f b\mo =_{T(\Gamma)} ab \underline{a\mo a} ac\mo c\mo f b\mo =_{T(\Gamma)} \underline{ab}ac\mo c \mo f b \mo =_{T(\Gamma)} b\underline{a \mo a} c\mo c\mo f b \mo \\ &=_{T(\Gamma)} b c\mo c\mo f b \mo  
        \end{split}
    \end{equation*}
    We do the same for $w_2$:
    \begin{equation*}
        \begin{split}
            w_2 &= \underline{d d\mo} c \mo d c\mo d\mo b f b \mo =_{T(\Gamma)} c\mo \underline{d c\mo} d\mo b f b\mo =_{T(\Gamma)} c\mo c\mo \underline{d d\mo} b f b\mo =_{T(\Gamma)} c\mo c\mo b f b\mo
        \end{split}
    \end{equation*}
    We can now see that $b c\mo c\mo f b \mo$ and $c\mo c\mo b f b\mo$ differ by a sequence of letter shuffles, hence they represent the same element in $T(\Gamma)$. See Figure \ref{fig:conrete example 1} for an illustration of the corresponding van Kampen diagram. So $w_1$ and $w_2$ represent the same element in $T(\Gamma)$ as well. Of course, one could have also considered the word $w_1 w_2 \mo$ and then joined letters and freely reduce until either one is left with the empty word (so $w_1$ and $w_2$ represent the same elements in $T(\Gamma)$) or one cannot join letters or delete subwords that contain a letter and its inverse anymore (so $w_1$ and $w_2$ do not represent the same elements in $T(\Gamma)$).
\end{example}

%%%%%%%%%%%%%%%%%%%%%%%%%%%%%%%%%%%%%%%%%%%%%%%%%%%%%%%%%%%%%%%%%%%%%%%

\subsection{\texorpdfstring{A solution to the word problem using $\mathcal{Q}$}{A solution to the word problem using Q}}

We now want to focus on words over the set of syllables $S$. As van Kampen diagrams over $Q$ a priori contain triangles, we have to consider a few more cases. As a result, we obtain a slightly different version of the two theorems we proved in the first subsection.
We start with an analogue to Lemma \ref{lemreducedwordsovervindiagrams}.

\begin{lemma}
    \label{lemreducedwordsindiagramsoverq}
    Let $D$ be a van Kampen diagram over $\mathcal{Q}$. If $\sigma$ is a subpath of the boundary cycle of $D$, labeled by a reduced word, then any dual curve of $D$ intersects $\sigma$ at most once.
\end{lemma}
\begin{proof}
    As in the proof of Lemma \ref{lemreducedwordsovervindiagrams}, let $\sigma$ be a subpath of the boundary of $D$, let $w_1 \dots w_m~\in~S^*$ denote the word labeling it and assume that there exists a dual curve of $D$ intersecting $\sigma$ twice. Analogously to the proof of Lemma \ref{lemreducedwordsovervindiagrams} we obtain if for every $1 \leq k \leq m$ we have $\supp(w_k) = \{u_k\}$ for $u_k \in V$ that $u_i = u_j$ and that $u_k$ is adjacent to $u_i = u_j$ in $\Gamma$ for every $i < k < j$, which is already enough to prove that $w_i$ and $w_j$ can be joined. Thus, we have proved that the word $w_1 \dots w_m$ labeling $\sigma$ is not reduced.
\end{proof}

We now want to study the possible types of dual curves in diagrams over $\mathcal{Q}$ a bit more. For this, we need the following quite simple, but very useful lemma.

\begin{lemma}
    \label{lemnumberofoddedgelabelsinatriangle}
    Let $\Delta$ be a triangle in a diagram $D$ over $\mathcal{Q}$. Then either all the exponents of the labels of the edges of $\Delta$ are even, or exactly two are odd.
\end{lemma}
\begin{proof}
    By definition, all the edges of $\Delta$ are labeled by (some power of) the same generator. So assume the labels of the edges of $\Delta$ are $a^{n_1}$, $a^{n_2}$ and $a^{n_3}$ for $a \in V$ and $n_1, n_2, n_3 \in \mathbb{N}_+$. Then the boundary label of $\Delta$ is some cyclic permutation of $a^{\pm n_1} a^{\pm n_2} a^{\pm n_3}$ or $a^{\pm n_3} a^{\pm n_2} a^{\pm n_1}$ and so $a^{\pm n_1} a^{\pm n_2} a^{\pm n_3} =_{T(\Gamma)} 1$ or $a^{\pm n_3} a^{\pm n_2} a^{\pm n_1} =_{T(\Gamma)} 1$. Thus $(\pm n_1) + (\pm n_2) + (\pm n_3) = 0$. So if one or three of the numbers $n_1,n_2,n_3$ are odd and the rest are even, the sum cannot be equal to zero. This shows the statement.
\end{proof}

We further need the following definition.

\begin{definition}[Relative orientation]
    \begin{enumerate}[label=(\roman*), font=\normalfont]
        \item Two opposite edges in a square or two edges in a triangle in $D$ are \emph{oriented the same relative to the dual curve crossing them} if one of them is oriented clockwise and the other is oriented counterclockwise.
        \item Two edges $e$ and $f$ crossed by a segment or an arc contained in a dual curve are \emph{oriented the same relative to the segment or arc} if the total number of squares and triangles that are crossed by the segment or arc and lie between $e$ and $f$ (with respect to the order induced by the segment), such that the two edges crossed by the segment or arc are not oriented the same relative to the dual curve crossing them is even.
        \item Two edges crossed by a circle that is embedded in a dual curve are \emph{oriented the same relative to the circle} if they are oriented the same relative to one of the segments contained in the circle which intersects them both.
    \end{enumerate}
\end{definition}

Note that the third notion does not depend on the segment we choose and hence is well-defined. If it is clear from the context we will sometimes not mention the segment, arc or circle the two edges are oriented relative to.

\begin{figure}[htbp]
    \centering
    \input{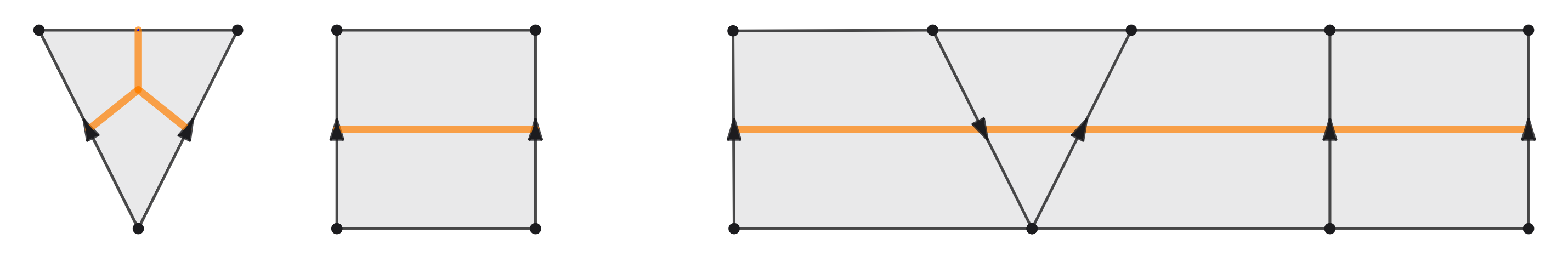}
    \caption{The edges $e_1$ and $e_2$ are oriented the same relative to the orange dual curve.}
    \label{fig:oriented the same relative to}
\end{figure}
We are now able to prove the following Proposition, which will make it possible to only consider dual curves that do not contain circles in our further investigations.
The reduction of triangles in the second case of the proof is inspired by an article by Genevois \cite[Proposition 3.3]{genevois2019geometryvankampendiagrams}, the rest of the proof is novel.

\begin{proposition}
    \label{propnohomtrivcircleoverq}
    Let $D$ be a diagram over $\mathcal{Q}$ that contains a minimal number of triangles among all diagrams with the same boundary label. Let $\gamma$ be a dual curve in $D$. If $\gamma$ crosses a triangle, it cannot contain a homotopically trivial embedded circle (in $D$).
\end{proposition}
\begin{proof}
    Let $\gamma$ be a dual curve like in the statement and $C \subset \gamma$ be a homotopically trivial embedded circle such that $C$ is minimal among all such circles with respect to the number of $2$-cells it encloses (including the ones in which $C$ lies). As $\gamma$ crosses a triangle, $\gamma$ cannot be a circle, so the set of $2$-cells in which $C$ lies has to contain at least one triangle.
    \begin{claim}
        No subset of $\gamma$ lies in the $2$-cells that are enclosed by $C$ (excluding the ones containing $C$).
    \end{claim}
    If some subset of $\gamma$ would lie in the $2$-cells that are enclosed by $C$, because $C$ is homotopically trivial and dual curves cannot self-intersect, there has to be a smaller embedded circle in $\gamma$. But this is not possible by the minimality of $C$. Hence, the claim follows. \\
    
    Now, if $C$ crosses more than one triangle, there are two cases to consider. Either the $2$-cells crossed by $C$ are all triangles, or there is at least one square. In the first case, we can deduce from the above claim that there is no $2$-cell that is enclosed by $C$ but not crossed by it. We can then perform a sequence of flips like in Lemma \ref{lemmovesindiagrams} until we end up with two triangles that have two edges in common. Then we can perform a triangle-reduction like in Lemma \ref{lemmovesindiagrams} and obtain a diagram that has strictly less triangles (see Figure \ref{fig:pentagonalmovestoreducetrianglesinacircle(i)} for a visualization of this reduction process), which contradicts the assumption that $D$ contains a minimal number of triangles among all diagrams with the same boundary label. We therefore only have to consider the second case.
    \begin{figure}[H]
        \centering
        \input{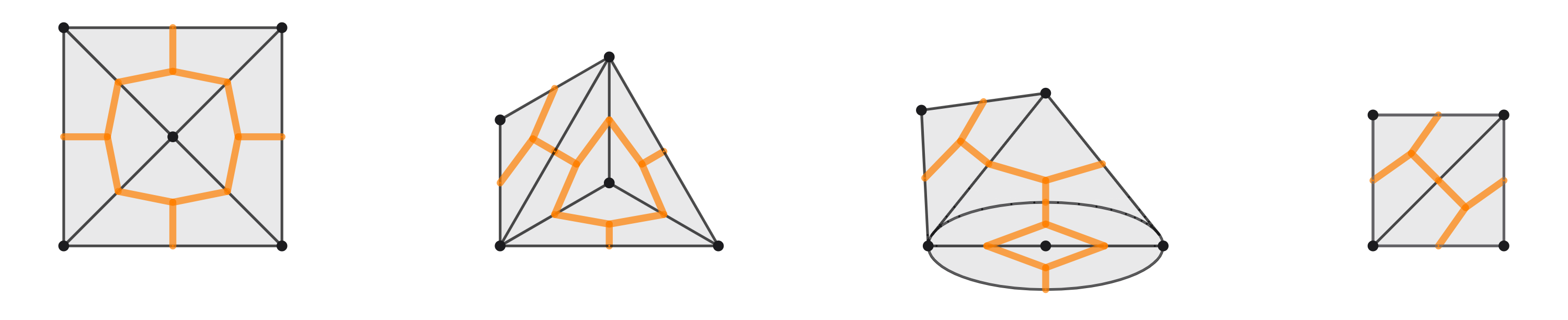}
        \caption{If $C$ crosses only triangles, we can reduce the number of triangles in $D$, a contradiction.}
        \label{fig:pentagonalmovestoreducetrianglesinacircle(i)}
    \end{figure}
    In this case, and if there are at least two triangles crossed by $C$, we can do the following to reduce the number of triangles that are crossed by $C$: Pick two triangles such that there is an arc that is contained in $C$ and that intersects both triangles. Then we can perform a sequence of pentagonal moves like in Lemma \ref{lemmovesindiagrams} to move the triangles next to each other. Finally, by the claim above, we can perform a flip to obtain an embedded circle that contains one less triangle.
    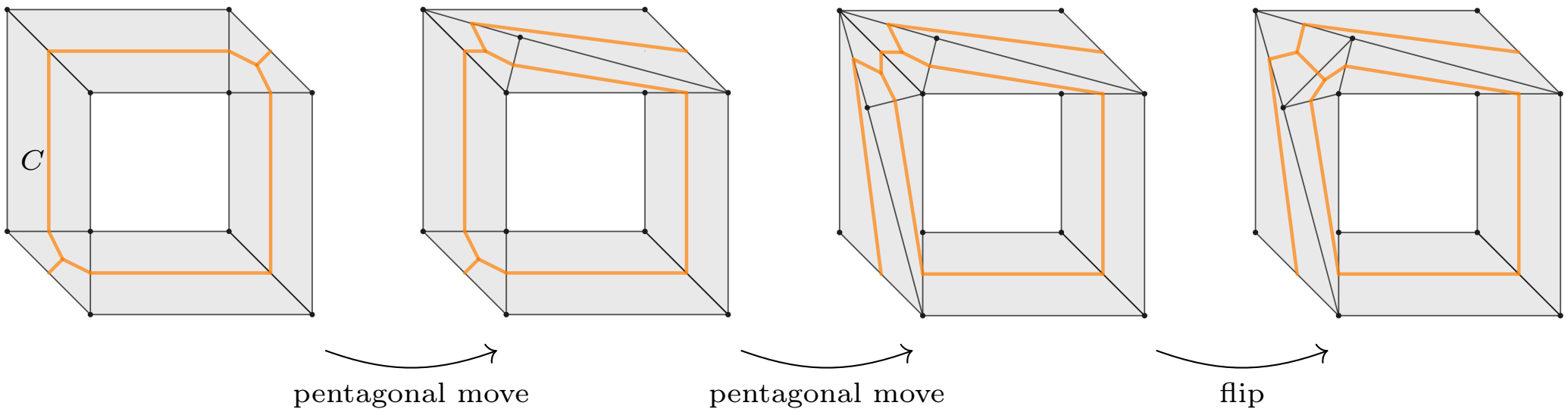
\begin{figure}[H]
        \centering
        \begin{overpic}[width=0.42\textwidth]{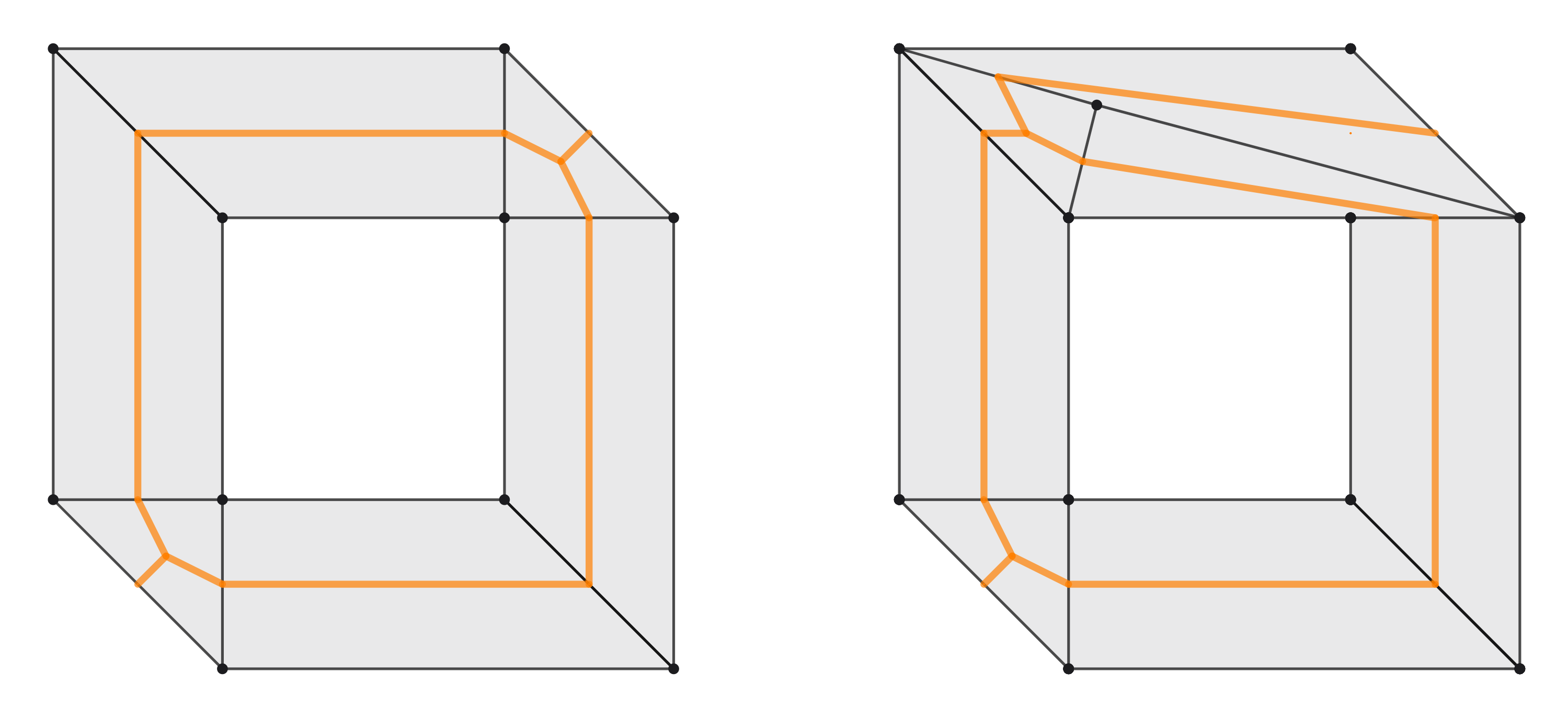}
        %\put(-10, 20){(ii)}
        \put(5, 22){\tiny $C$}
        \begin{tikzpicture}[overlay]
            \draw[->] (3,-0.1) to[bend right=20] node[below] {\tiny pentagonal move} (4.5,-0.1);
        \end{tikzpicture}
        \begin{tikzpicture}[overlay]
            \draw[->] (6.5,-0.1) to[bend right=20] node[below] {\tiny pentagonal move} (8,-0.1);
        \end{tikzpicture}
        
\end{overpic}
        \hspace{0.15cm}
        \begin{overpic}[width=0.42\textwidth]{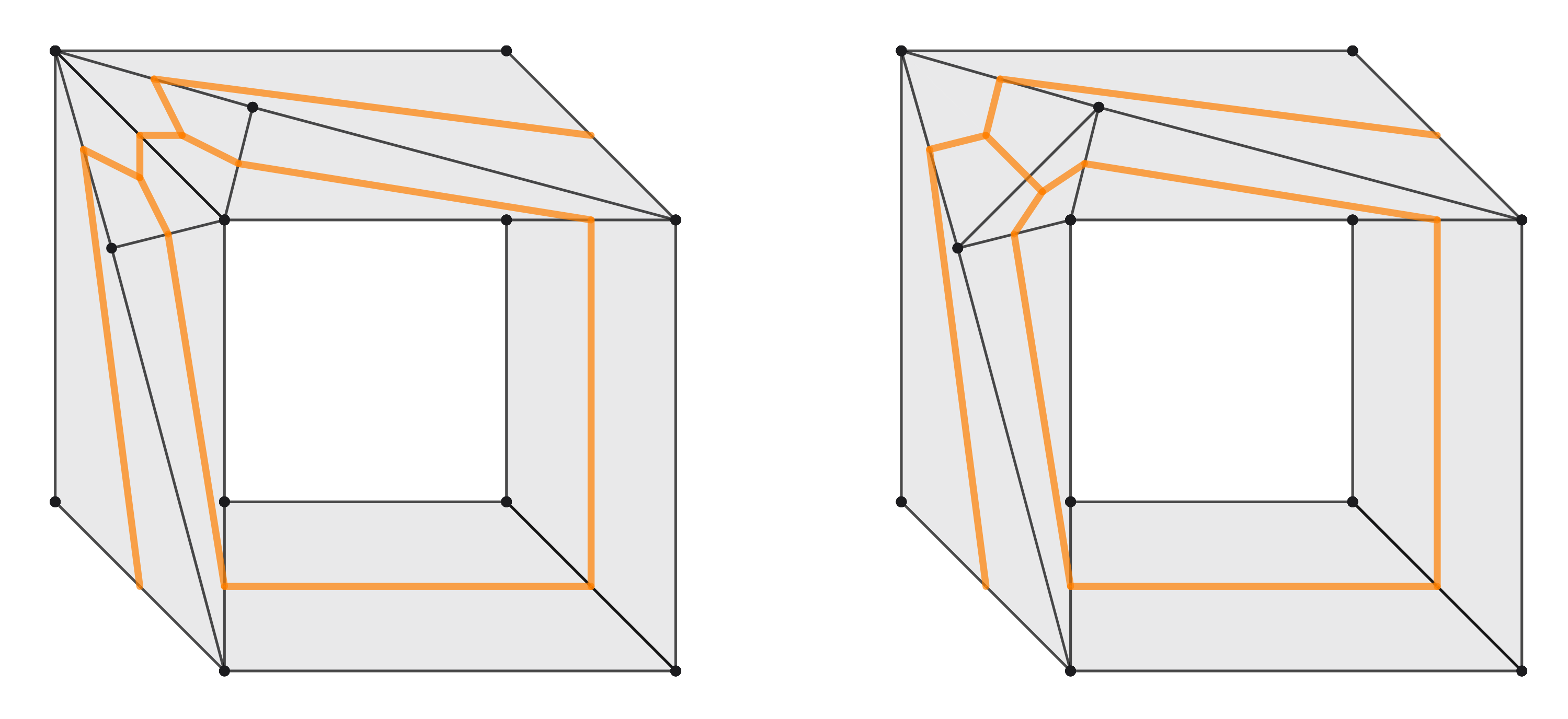}
        \begin{tikzpicture}[overlay]
            \draw[->] (3,-0.1) to[bend right=20] node[below] {\tiny flip} (4.5,-0.1);
        \end{tikzpicture}
        
\end{overpic}
        \par
        \vspace{0.8cm}
        \caption{Reducing the number of triangles crossed by $C$, shown in a subdiagram of $D$.}
        \label{fig:pentagonalmovestoreducetrianglesinacircle(ii)}
    \end{figure}
    Hence, we can assume that $C$ only crosses one triangle. Now, because $C$ is minimal, there are no smaller embedded circles in the $2$-cells enclosed by $C$. Hence, every dual curve that crosses $C$ has in the diagram consisting of the $2$-cells enclosed by $C$ the structure of a tree (taking the triangles as vertices and the arcs as edges). 
    \begin{claim}
        \label{clanumberofsquareseven}
        The number of squares where $C$ is crossed by a dual curve $\delta$ and where the power of the generator that labels the two edges of the square that are crossed by $\delta$ is odd, is even.
    \end{claim} 
    Let $O$ be the set of the squares described in the claim. We want to see that $|O|$ is even. For this we want to define an equivalence relation on $O$ such that in each equivalence class there are exactly two squares of $O$. This implies the claim.
    
    To define the equivalence relation, start with some arbitrary square in $O$. We follow the dual curve that crosses this square into the diagram enclosed by $C$ until we reach a triangle. Up to this point, the arc was labeled by some odd power of some generator. Now by Lemma \ref{lemnumberofoddedgelabelsinatriangle}, precisely two edges of the triangle under consideration are labeled by some odd power. The one that is crossed by the arc that leads back to the square we started with, and another one. We continue by following the other one. By doing so at every triangle we are crossing, we finally reach another square that is crossed by $C$. We define this square to be equivalent to the square we started with.
    
    Note that every dual curve that crosses $C$ has in the diagram consisting of all $2$-cells enclosed by $C$ the structure of a $3$-regular tree, where at each vertex either zero or exactly two arcs are labeled by an odd power of the generator. So, any two paths constructed above that start at some leaf (that is labeled by an odd power) and end at another leaf (that is also labeled by an odd power) have to have empty intersection. Hence, if we start with any square in $O$, we always end up in another unique square in $O$. This shows that the defined equivalence relation has the property we wanted, and hence the claim is proved. See Figure \ref{fig:pentagonalmovestoreducetrianglesinacircle(iii)} for a visualization of the argument. 
    \begin{figure}[htbp]
        \centering
        \input{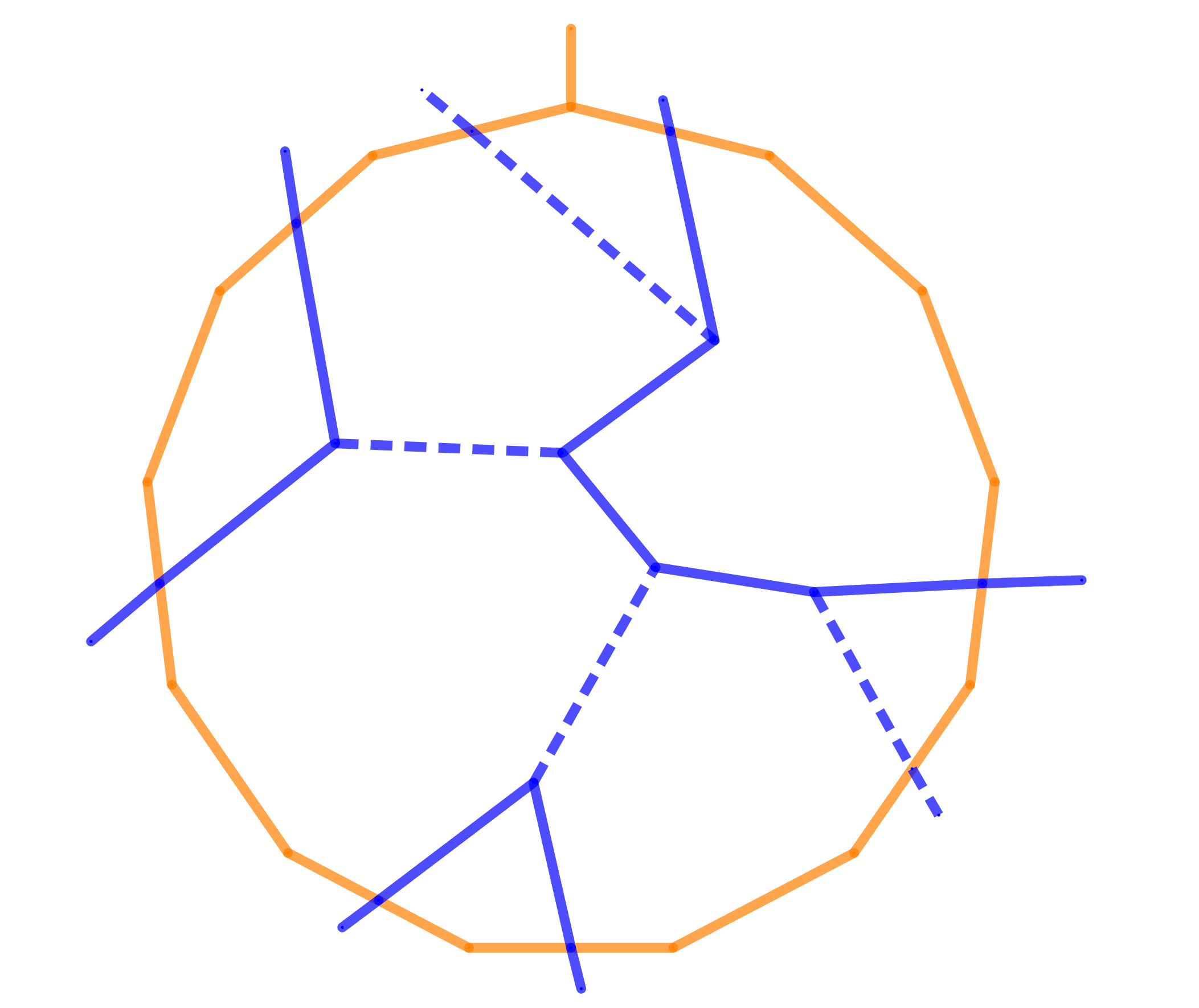}
        \caption{A dual curve $\delta$ crossing $C \subset \gamma$. The dashed segments are labeled by an even power, the normal ones by an odd power.}
        \label{fig:pentagonalmovestoreducetrianglesinacircle(iii)}
    \end{figure}
    Let $v$ be the label of $\gamma$ like in Definition \ref{deflabelofadualcurve}. Then there are four types of squares that are crossed by $C$:
    \begin{enumerate}[label=(\roman*), font=\normalfont]
        \item the squares whose edges are labeled by some power of $v$ and some even power of some other generator
        \item the squares whose edges are labeled by some power of $v$ and some odd power of some other generator $u$ such that $[u,v] \in E$ 
        \item the squares whose edges are labeled by some power of $v$ and some odd power of some other generator $u$ such that $[u,v\rangle \in E$ 
        \item the squares whose edges are labeled by some power of $v$ and some odd power of some other generator $u$ such that $[v,u\rangle \in E$ 
    \end{enumerate}
    In squares of type (i)--(iii), the (parallel) edges that are crossed by $C$ are oriented in the same direction relative to $C$.
    Only in case (iv), the edges are not labeled in the same direction relative to $C$. But now, each square of type (iv) corresponds to some dual curve as in Claim \ref{clanumberofsquareseven} above. Hence, the total number of squares of type (iv) is also even.
    
    In particular, the number of squares crossed by $C$ such that the parallel edges of it that are crossed by $C$ are not oriented the same relative to $C$ is even, hence the two edges of the triangle that are crossed by $C$ are oriented the same relative to $C$. They are also labeled by the same power of $v$, but this is a contradiction, as the third edge of the triangle had to be labeled by $1$, which is not possible. It follows that such a circle $C$ cannot exist, which concludes the proof.
\end{proof}

We are now able to prove the analogue to Theorem \ref{thmreducedminimalwordlength}.

\begin{theorem}
\label{thmreducedminimalsylllength}
    Let $w \in S^*$ be a word representing $g \in T(\Gamma)$. Then $w$ is reduced if and only if it has minimal syllable length among all words that represent $g$.
\end{theorem}
\begin{proof}
    Analogously to the proof of Theorem \ref{thmreducedminimalwordlength} we can rewrite a non-reduced word $w_1 \dots w_n$ over $S$ as 
    $$
    \quad w_1 \dots w_{i-1}(w_i \varphi_{w_{i+1} \dots w_{j-1}}(w_j))\varphi_{w_j}(w_{i+1}) \dots \varphi_{w_j}(w_{j-1}) w_{j+1} \dots w_n, \quad \text{ or }
    $$ 
    $$
    \quad w_1 \dots w_{i-1}\varphi_{w_j}(w_{i+1}) \dots \varphi_{w_j}(w_{j-1}) w_{j+1} \dots w_n,
    $$ 
    for syllables $w_i,w_j$ that can be joined, depending on whether $w_i \mo = \varphi_{w_{i+1} \dots w_{j-1}}(w_j)$ or not. Hence, we can decrease the syllable length of the word.
    
    Now, let us assume that $w$ is reduced. Fix a word $u$ of minimal syllable length representing $g$ in $T(\Gamma)$. As a consequence, there exists a van Kampen diagram $D$ whose boundary is labeled by $uw \mo$. Notice that the word $u$ is also reduced according to the previous paragraph.
    Now it follows from Proposition \ref{propnohomtrivcircleoverq} that we may assume that every dual curve in $D$ is either a circle or it has the structure of a tree. Further, it follows from Lemma \ref{lemreducedwordsindiagramsoverq} that the only possible trees are segments that cross exactly two edges of the boundary of $D$ corresponding to two syllables of $u$ and $w \mo$. In particular, we may assume that $D$ contains no triangles. Thus, it follows from Corollary \ref{corminimaldiagrams} that we can also assume that $D$ does not contain any circles and so the only dual curves that are possible are segments that cross exactly two edges of the boundary of $D$ corresponding to two syllables of $u$ and $w \mo$, respectively.
    
    But now the assertion follows analogously to the proof of Theorem \ref{thmreducedminimalwordlength}.
\end{proof}

\begin{corollary}
\label{corwordproblemintraags}
    The word problem for T-RAAGs is solvable.
\end{corollary}
\begin{proof}
    The algorithm works exactly like in Corollary \ref{corwordproblemintraagsoverv} but that we shuffle, join and delete syllables and not letters. We also rewrite two consecutive syllables that have the same support as one syllable. Theorem \ref{thmreducedminimalsylllength} then gives us the necessary criterion for when a word is equal to $1$ in $T(\Gamma)$.
\end{proof}

The following is a reproof of a theorem in the thesis by Foniqi \cite[Theorem 3.4.13]{foniqiartinandtwistedartingroups} and the analogous statement to Theorem \ref{thmreducedwordsintraagsgeneratorshuffle} for words over $S$. Here, $l(u)$ for $u \in S^*$ is the word length of the word over $V^\pm$ we obtain when we split every syllable in $u$ into its standard generators.

\begin{theorem}[Normal form for words over S]
\label{thmreducedwordsintraagssyllshuffle}
    Every element $g \in T(\Gamma)$ can be represented by a reduced word $w = w_1 \dots w_n \in S^*$. Moreover, if there exist two reduced words $u,v \in S^*$ representing $g$, then we can obtain one word from the other via a finite sequence of syllable shuffling. In particular, $l(u) = l(v)$ and $\lambda(u) = \lambda(v)$.
\end{theorem}
\begin{proof}
    The first statement is clear. See Corollaries \ref{corwordproblemintraagsoverv} and \ref{corwordproblemintraags} for a concrete algorithm.
    
    Since $uv^{-1}$ equals $1$ in $T(\Gamma)$, there exists a van Kampen diagram $D$ over $\mathcal{Q}$ whose boundary is labeled by $uv^{-1}$.
    Like in the proof of Theorem \ref{thmreducedminimalsylllength}, we can assume that every dual curve in $D$ is a segment that crosses precisely two edges of the boundary of $D$ corresponding to two syllables of $u$ and $w \mo$ respectively. Then the assertion follows analogously to the proof of Theorem \ref{thmreducedwordsintraagsgeneratorshuffle} but with the slight difference that a crossing of two dual curves (so a square) in $D$ does not correspond to a shuffle of letters but to a shuffle of syllables.
\end{proof}

\begin{example}
    We review Example \ref{exreducingwordsandcomparingthem} but this time we consider words over $S$. So, let $\Gamma$ be again given as in Example \ref{exreducingwordsandcomparingthem}.
    We consider the words 
    $$
    w_1 = aaba^2 c^{-2} f b\mo \quad \text{and} \quad w_2 =d d\mo c \mo d c\mo d\mo b f b \mo
    $$ 
    over $S$. To check whether the words represent the same element, we first join all the syllables that can be joined, rewrite consecutive syllables that have the same support as one syllable and freely reduce: 
    \begin{equation*}
        \begin{split}
            w_1 &= \underline{aa}ba^2 c^{-2} f b\mo =_{T(\Gamma)} \underline{a^2b}a^2 c^{-2} f b\mo =_{T(\Gamma)} b \underline{a^{-2} a^2} c^{-2} f b \mo =_{T(\Gamma)} b c^{-2} f b \mo
        \end{split}
    \end{equation*}
    and
    \begin{equation*}
        \begin{split}
            w_2 &= \underline{d d\mo} c \mo d c\mo d\mo b f b \mo =_{T(\Gamma)} c \mo \underline{d c\mo} d \mo b f b \mo = _{T(\Gamma)} \underline{c \mo c\mo} d d \mo b f b \mo \\ &=_{T(\Gamma)} c^{-2} \underline{d d \mo} b f b \mo =_{T(\Gamma)} c^{-2} b f b \mo
        \end{split}
    \end{equation*}
    We can now see that $b c^{-2} f b \mo$ and $c^{-2} b f b \mo$ differ by a sequence of syllable shuffles, hence they represent the same element in $T(\Gamma)$. So $w_1$ and $w_2$ represent the same element in $T(\Gamma)$ as well.
\end{example}

\section{Cayley graphs} \label{subsec1.3}
In this section, we want to study the Cayley graphs of T-RAAGs with respect to the standard generating set $V$. More precisely, we want to prove that these Cayley graphs are isomorphic to the Cayley graphs of the underlying RAAG and hence so-called median graphs.
As described in the introduction, this provides a solution to the conjugacy problem.

\subsection{Median graphs}

We begin by introducing median graphs. To do so, we will denote a simple graph by $X$, in contrast to the defining (simple and finite) graphs of T-RAAGs which we denoted by $\Gamma$.

\begin{definition}[Median graph]
    A connected simple graph $X$ is \emph{median} if any three vertices $x,y,z$ in $X$ admit a unique median point, i.e. a vertex $m$ in $X$ satisfying
    $$
        d(x,y) = d(x,m)+d(m,y) \quad \text{and} \quad
        d(x,z) = d(x,m)+d(m,z) \quad \text{and} \quad
        d(y,z) = d(y,m)+d(m,z).
    $$
    So $m$ is the unique vertex that belongs to a geodesic between any pair of vertices in $\{x,y,z\}$.
\end{definition}

\begin{figure}[htbp]
    \centering
    \input{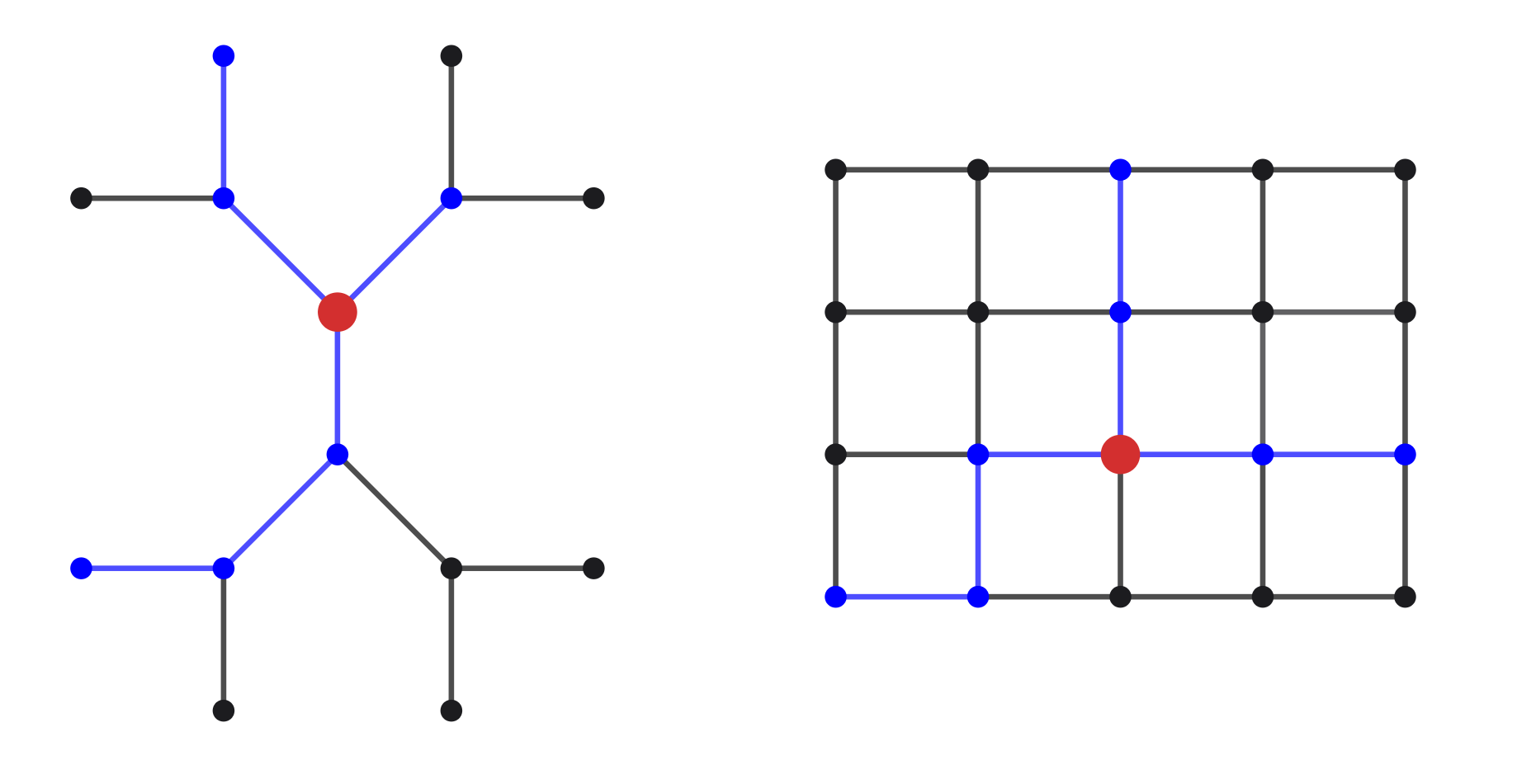}
    \caption{Two median graphs and the median points of the vertices $\{x,y,z\}$.}
    \label{fig:examplemediangraphs}
\end{figure}

\begin{example}
    Median graphs are a generalization of trees in which the median of three nodes is defined as the central point of the tripod they span (see Figure \ref{fig:examplemediangraphs}). However, there are many median graphs that differ significantly from trees. For instance, the product of two median graphs is itself a median graph; consequently, the infinite grid drawn in a plane is also median.

    In the opposite direction, one finds that many graphs are not median. For instance, a median graph contains no subgraphs isomorphic to $K_3$ or $K_{2,3}$ (where $K_{2,3}$ represents two 4-cycles joined along two consecutive edges): the three vertices in a copy of $K_3$ have no median vertex, while the three pairwise non-adjacent vertices in a copy of $K_{2,3}$ have two median vertices.
\end{example}

\subsection{Cayley graphs of T-RAAGs}

The following theorem is the motivation for us to be interested in median graphs.

\begin{theorem}[{\cite[Theorem 15.1.1]{genevoismediangraphs}}
    \label{thmraagcayleygraphismedian}]
    Let $\Gamma = (V,E)$ be a finite simple graph. The undirected Cayley graph $\Cay(A(\Gamma),V)$ is median.
\end{theorem}

We now want to prove the analogous theorem for T-RAAGs. For this we need the following definition and lemma.

\begin{definition}[Shuffling past a syllable]
    Let $w = w_1 \dots w_n \in S^*$ be a reduced word. We say a syllable $w_j$ \emph{can be shuffled past} another syllable $w_i$ if there exists a sequence of syllable shuffles that ends with 
    shuffling $w_j$ (or $w_j \mo$) past $w_i$ (or $w_i \mo$).
\end{definition}

The following lemma shows that the preceding definition is reasonable.
Note that the second statement implies the first. 

\begin{lemma}
\label{lemshufflesylpastanothersylisunique}
    Let $w = w_1 \dots w_n \in S^*$ be a reduced word and $i \in \{1,\dots,n\}$.
    Then there exists a sequence of syllable shuffles such that precisely the syllables of $w_1 \dots w_{i-1}$ that can be shuffled past $w_i$ get shuffled past $w_i$ exactly once. Furthermore, the set of syllables of $w_1 \dots w_{i-1}$ that cannot be shuffled past $w_i$ is invariant under syllable shuffles.
\end{lemma}
\begin{proof}
    Let $v_l \in V$ be such that for every $1 \leq l \leq n$ we have $\supp(w_l) = \{v_l\}$. Define two sets $P$ and $T$ of syllables of $w$ recursively by going through $w_1 \dots w_{i-1}$ from right to left. For a syllable $w_j$ we do the following. If $\{v_j,v_l\} \in E$ for every $l \in \{j+1, \dots, i-1\}$ with $w_l \in T$, and for $l = i$, then put $w_j$ in $P$. If this is not the case, put $w_j \in T$. In this manner, we partition the set of syllables of $w_1 \dots w_{i-1}$ into $P$ and $T$.
    
    If $w_j \in P$, we can (starting from the right) first shuffle all the syllables in $w_{j+1} \dots w_{i-1}$ that are also in $P$ past $w_i$ and then shuffle $w_j$ past $w_i$. If $w_j \in T$, there is a syllable $w_{j_1} \in T$ in $w_{j+1} \dots w_{i}$  such that $\{v_j,v_{j_1}\} \notin E$. Iteratively, we get a sequence of syllables $w_{j_1}, w_{j_2},\dots, w_{j_m} = w_i$ in $w_{j+1} \dots w_{i}$ such that all syllables in the sequence besides $w_i$ are in $T$ and $\{v_{j_k},v_{j_{k+1}}\} \notin E$ for all $1 \leq k \leq m-1$. Hence, $w_j$ cannot shuffle past $w_i$. Indeed, if $w_j$ could shuffle past $w_i$, then $w_{j_1}$ could either shuffle past $w_j$ or past $w_i$. As the former is not possible by construction, the latter would be true. Inductively, we would find that $w_{j_{m-1}}$ could shuffle past $w_i$, a contradiction. Hence, $P$ is precisely the set of syllables of $w_1 \dots w_{i-1}$ that can shuffle past $w_i$ and $T$ are precisely the syllables of $w_1 \dots w_{i-1}$ that cannot shuffle past $w_i$. This shows the first statement.
    
    We now want to see that shuffling any two syllables $w_j$ and $w_{j+1}$ in $w_1 \dots w_n$ does not change the set $T$ (for the new word) and that $T$ (for the new word) remains the set of all syllables that come before $w_i$ and cannot be shuffled past $w_i$, because then we are done.
    
    Note that the second statement follows directly from the discussion above.
    For the first statement, note that if at least one of the syllables $w_j$ or $w_{j+1}$ is not in $T$, the order of the syllables in $T$ does not change when shuffling, hence for every syllable in $T$ the sequence of syllables in $T$ as described above stays the same and so every syllable in $T$ stays in $T$. So assume $w_j,w_{j+1} \in T$. 
    Then for all syllables in $T$ the sequence of syllables as above also does not change, because $\{v_j,v_{j+1}\} \in E$ implies for every syllable in $T$ that not both $v_j$ or $v_{j+1}$ are in this sequence.
    So we have shown that each syllable in $T$ stays in $T$ if we shuffle any two syllables $w_j$ and $w_{j+1}$. But by shuffling $w_j$ and $w_{j+1}$ again, we see that this implies that $T$ can also not get larger, hence the second statement of the lemma follows.
\end{proof}

We are now able to prove the main theorem of the section. As mentioned in the introduction, it has been stated by Foniqi \cite[Theorem 5.9]{foniqi2024twistedrightangledartingroups} but the proof does not work as stated.

\begin{theorem}[Cayley graph isomorphism]
    \label{thmcayraagcongcaytraag}
    Let $\Gamma$ be a finite mixed graph and $\bar{\Gamma}$ its underlying simple graph. Then $$\Cay(T(\Gamma),V) \cong \Cay(A(\bar{\Gamma}),V)$$ as undirected graphs.
\end{theorem}
\begin{proof}
    Define a map $\phi :\; T(\Gamma) \to  A(\bar{\Gamma})$ by setting
    $$
    \phi(w_1 \dots w_m) = w_1 \varphi_{(w_1 \dots w_m),w_2}(w_2) \dots \varphi_{(w_1 \dots w_m),w_m}(w_m),
    $$
    where $w_1 \dots w_m$ is the shortlex smallest word over $S$ representing the considered element, for some fixed order $v_1 < \dots < v_n$ on the generators of $T(\Gamma)$. In particular, by the easy part of the proof of Theorem \ref{thmreducedminimalsylllength}, $w_1 \dots w_m$ is reduced. Moreover, let $\varphi_{(w_1 \dots w_m),w_j}(w_j) := \varphi_{w_{i_{j,1}} \dots w_{i_{j,k_j}}}(w_j)$, where $w_{i_{j,1}} \dots w_{i_{j,k_j}}$ are the syllables of $w_1 \dots w_{j-1}$ that can be shuffled past $w_j$. For a visualization of the map $\phi$ in a simple example, see Figure \ref{fig:proofideacaygraphsisom}.
    \begin{claim}
        \label{cla1thmcayraagcongcaytraag}
        The map $\phi$ is well-defined.
    \end{claim}
    This follows from the fact that each element in $T(\Gamma)$ is represented by exactly one (reduced) shortlex smallest word. It follows from Lemma $\ref{lemshufflesylpastanothersylisunique}$ that $\phi$ indeed measures which sign each syllable $w_i$ in the word would have if all syllables that can be shuffled past $w_i$ would get shuffled past $w_i$, or equivalently, if $w_i$ would get shuffled as far to the beginning of the word as possible.
    \begin{claim}
        \label{cla2thmcayraagcongcaytraag}
        The map $\phi$ is bijective.
    \end{claim}
    We have $\phi = \iota \circ \tau$ where $\tau$ is defined like $\phi$, but sends $w_1 \dots w_m$ to a word representing an element in $T(\Gamma)$ and $\iota$ sends each shortlex smallest (reduced) word representing an element in $T(\Gamma)$ to itself, viewed as an element in $A(\bar{\Gamma})$. Clearly $\iota$ is bijective. We claim $\tau \circ \iota \mo = \phi \mo$.
    
    Indeed, for $w_1 \dots w_m$, a shortlex smallest (reduced) word representing an element in $T(\Gamma)$ it is 
    \begin{equation*}
    \begin{split}
        (\tau \circ \iota \mo \circ \iota \circ \tau) (w_1 \dots w_m) &= (\tau \circ \tau) (w_1 \dots w_m) \\
        &= \tau\left(w_1 \varphi_{(w_1 \dots w_m),w_2}(w_2) \dots \varphi_{(w_1 \dots w_m),w_m}(w_m)\right) \\
        &= w_1 \varphi_{(w_1 \dots w_m),w_2}^2(w_2) \dots \varphi_{(w_1 \dots w_m),w_m}^2(w_m) \\
        &= w_1 \dots w_m
    \end{split}
    \end{equation*}
    where the third and last equation follow from Remark \ref{rempropertiesofphi}. The reverse direction follows analogously.
    \begin{claim}
        \label{cla3thmcayraagcongcaytraag}
        Two vertices $v$,$w$ in $\Cay(T(\Gamma),V)$ are adjacent if and only if $\phi(v)$ and $\phi(w)$ are adjacent in $\Cay(A(\bar{\Gamma}),V)$.
    \end{claim}
    Let $v$ and $w$ be two adjacent vertices in $\Cay(T(\Gamma),V)$. Then $v$ and $w$ are two elements in $T(\Gamma)$ that can be represented by a unique shortlex shortest word and as they are adjacent in $\Cay(T(\Gamma),V)$, we have $ws =_{T(\Gamma)} v$ for some $s \in V^\pm$. We also write $w = w_1 \dots w_m$ and $v = v_1 \dots v_{m'}$ for the shortlex shortest representatives of $w$ and $v$, respectively.
    
    We claim $|ws| = |w| \pm 1$. Indeed, either $s$ cannot be joined with some syllable in $w$, then $ws$ is reduced and $|ws| = |w| + 1$, or $s$ can be joined with some syllable $u$ in $w$. If the latter is the case, either $s$ in- or decreases the power of $u$ by $1$. If $u$ and $s$ do not cancel, we are done. If they do, we have $|u| = 1$ and that $w'$ is reduced, where $w'$ is the word obtained from $w$ by deleting $u$. If $w'$ was not reduced, there were two syllables in $w'$ that could be joined, but as $w$ is reduced, they have to come before and after $u$ in $w$, respectively. But as $s$ could shuffle past the latter syllable, the latter syllable could also shuffle past $u$, hence $w$ would not have been reduced.
    
    Hence, $|ws| = |w| \pm 1$ and without loss of generality we can assume $|w| + 1 = |ws| = |v|$. If this is not the case, switch the roles of $w$ and $v$.
    
    Now it follows from Theorem \ref{thmreducedwordsintraagsgeneratorshuffle} that $ws =_{T(\Gamma)} v$ for some $s \in V^\pm$ if and only if 
    \begin{equation}
    \label{eq1thmcayraagcongcaytraag}
        w_1 \dots w_i \varphi_{w_{i+1}\dots w_m} (s) \varphi_s(w_{i+1} \dots w_m) = v_1 \dots v_{m'}
    \end{equation}
    where $w_1 \dots w_i \varphi_{w_{i+1}\dots w_m} (s) \varphi_s(w_{i+1} \dots w_m)$ is a shortlex shortest, reduced word over $S$ representing $ws$ and $m' = m$ if $s$ can be joined with a syllable in $w$ and $m' = m+1$ if not. Assume first that $s$ can be joined with a syllable in $w$ and $m' = m$. Then (\ref{eq1thmcayraagcongcaytraag}) is equivalent to 
    \begin{equation}
    \label{eq2thmcayraagcongcaytraag}
    \begin{split}
        w_j &= v_j \quad \text{for} \quad j = 1, \dots i-1 \quad \text{and} \\
        \varphi_s(w_{j}) &= v_j \quad \text{for} \quad j = i+1, \dots, m \quad \text{and} \\
        w_i \varphi_{w_{i+1}\dots w_m} (s) &= v_i.
    \end{split}
    \end{equation}
    Now the first set of equations in (\ref{eq2thmcayraagcongcaytraag}) implies that
    \begin{equation}
    \label{eq3thmcayraagcongcaytraag}
        \varphi_{(w_1 \dots w_m),w_j}(w_j) = \varphi_{(v_1\dots v_{m}),v_j}(v_j) \quad \text{for} \quad j = 1, \dots, i-1.
    \end{equation}
    Further, (\ref{eq2thmcayraagcongcaytraag}) implies that
    $$
    \varphi_{(w_1 \dots w_i \varphi_{w_{i+1}\dots w_m} (s) \varphi_s(w_{i+1} \dots w_m)),\varphi_s(w_j)}\left( \varphi_s (w_j)\right) = \varphi_{(v_1\dots v_{m}),v_{j}}(v_{j}) \quad \text{for} \quad j = i+1, \dots, m,
    $$
    which in turn is equivalent to
    \begin{equation}
    \label{eq4thmcayraagcongcaytraag}
        \varphi_{(w_1\dots w_m),w_j}( w_j) = \varphi_{(v_1\dots v_{m}),v_{j}}(v_{j}) \quad \text{for} \quad j = i+1, \dots, m.
    \end{equation}
    Indeed, fix some $j \in \{i+1,\dots, m\}$. Then a syllable in $w_1 \dots w_i \varphi_{w_{i+1}\dots w_m} (s) \varphi_s(w_{i+1} \dots w_m)$ can be shuffled past $\varphi_s(w_j)$ if and only if the corresponding syllable in $w_1 \dots w_m$ can be shuffled past $w_j$. Further, it follows from Remark \ref{rempropertiesofphi} that each syllable in $w_1 \dots w_i \varphi_{w_{i+1}\dots w_m} (s) \varphi_s(w_{i+1} \dots w_m)$ besides the $i$-th syllable changes $\varphi_s(w_j)$ in the same way that $w_j$ does. As $s$ could shuffle past $w_j$, the $i$-th syllable can shuffle past $w_j$ and the additional $\varphi_{w_{i+1} \dots w_m}(s)$ swaps $\varphi_s(w_j)$ back to $w_j$. Thus, 
    $$
    \varphi_{(w_1 \dots w_i \varphi_{w_{i+1}\dots w_m} (s) \varphi_s(w_{i+1} \dots w_m)),\varphi_s(w_j)}\left( \varphi_s (w_j)\right) = \varphi_{(w_1\dots w_m),w_j}( w_j).
    $$
    Lastly, (\ref{eq2thmcayraagcongcaytraag}) implies
    \begin{equation}
    \label{eq5thmcayraagcongcaytraag}
        \varphi_{(w_1 \dots w_n),w_i}(w_i) \varphi_{(w_1 \dots w_n),w_i}( \varphi_{w_{i+1} \dots w_n}(s)) = \varphi_{(v_1 \dots v_{m}),v_i}(v_i).
    \end{equation}
    By exactly the same argumentation and the second property in Remark \ref{rempropertiesofphi}, we also get that (\ref{eq3thmcayraagcongcaytraag}), (\ref{eq4thmcayraagcongcaytraag}) and (\ref{eq5thmcayraagcongcaytraag}) together imply (\ref{eq2thmcayraagcongcaytraag}), such that (\ref{eq2thmcayraagcongcaytraag}) is equivalent to (\ref{eq3thmcayraagcongcaytraag}) together with (\ref{eq4thmcayraagcongcaytraag}) and (\ref{eq5thmcayraagcongcaytraag}).
    
    Putting (\ref{eq3thmcayraagcongcaytraag}), (\ref{eq4thmcayraagcongcaytraag}) and (\ref{eq5thmcayraagcongcaytraag}) together, we see that they together are equivalent to
    \begin{equation}
    \label{eq6thmcayraagcongcaytraag}
    \begin{split}
        & \varphi_{(w_1 \dots w_m),w_1}(w_1) \dots \varphi_{(w_1 \dots w_m),w_{i-1}}(w_{i-1}) \\ & \varphi_{(w_1 \dots w_m),w_i}(w_i) \varphi_{(w_1 \dots w_m),w_i}( \varphi_{w_{i+1} \dots w_m}(s)) \\ & \varphi_{(w_1\dots w_m),w_{i+1}}( w_{i+1}) \dots \varphi_{(w_1\dots w_m),w_m}( w_m) \\
        &= \varphi_{(v_1\dots v_{m}),v_1}(v_1) \dots \varphi_{(v_1\dots v_{m}),v_{i-1}}(v_{i-1})  \varphi_{(v_1 \dots v_{m}),v_i}(v_i) \varphi_{(v_1\dots v_{m}),v_{i+1}}(v_{i+1}) \dots \varphi_{(v_1\dots v_{m}),v_{m}}(v_{m}).
    \end{split}
    \end{equation}    
    The first term of the equation is equal to $\phi(w) \varphi_{(w_1 \dots w_m),w_i}( \varphi_{w_{i+1} \dots w_m}(s))$ as elements in the RAAG $A(\Bar{\Gamma})$ and the second term is equal to $\phi(v)$, hence we get 
    $$
    \phi(w) \varphi_{(w_1 \dots w_m),w_i}( \varphi_{w_{i+1} \dots w_m}(s)) =_{A(\Bar{\Gamma})} \phi(v),
    $$
    so $\phi(w)$ and $\phi(v)$ are adjacent in $\Cay(A(\bar{\Gamma}), V)$. The case were $s$ cannot be joined with a syllable in $w$ and hence $m' = m+1$ works (up to a shift of indices) analogously. As at each step we actually proved equivalences, we have proven the claim. Alternatively, the backwards direction of the claim follows analogously to the forward direction, by considering $\phi \mo$.
    
    Claim \ref{cla1thmcayraagcongcaytraag}, \ref{cla2thmcayraagcongcaytraag} and \ref{cla3thmcayraagcongcaytraag} together prove that $\phi$ is an isomorphism.
\end{proof}

\begin{example}
    We want to give a geometric interpretation for $\phi$ in a very simple example:
    Let $T(\Gamma) = \Gp{a,b}{abab\mo}$, in particular $A(\Bar{\Gamma}) = \Gp{a,b}{aba\mo b\mo}$. We also define a total order on $V$ by setting $b < a$, so the unique shortlex smallest word that represents an element (in both groups) is of the form $b^n a^m$ for some $n,m \in \mathbb{Z}$. See Figure \ref{fig:proofideacaygraphsisom} for an illustration of the arguments.
    
    It is easy to see that $\phi(b^n a^m) = b^n \varphi_{b^n}(a^m)$. So we can evaluate $\phi$ by looking at the sign of the exponent of $a^m$ if we shuffled it to the beginning of the word, so past $b^n$. For $b^n$ this is, of course, trivial, as $b^n$ is already at the beginning of the word. Now 'looking at the sign of the exponent of every syllable if we shuffled it to the beginning of the word' is equivalent to 'looking at whether any (word length) shortest word that represents the element in consideration can start with $a$ or $b$, $a$ or $b\mo$, $a\mo$ or $b$, or $a\mo$ or $b\mo$'. This in turn is equivalent to 'looking at whether any geodesic between $1$ and the element in the Cayley graph can start with $a$ or $b$, $a$ or $b\mo$, $a\mo$ or $b$, or $a\mo$ or $b\mo$'. Thus, to evaluate $\phi$, we can look at the quadrant in which the element lies in the Cayley graph and then change the sign of the exponents according to the axes that bound the quadrant.
    
    As a concrete example, consider the element represented by $ba\mo$ (marked red in the Cayley graph below) in the T-RAAG. As shown in the figure below, this element lies in the red quadrant, so the one bounded by the $b$- and the $a$-axis. Hence, the shortlex smallest word representing $\phi(ba\mo)$ in $A(\Bar{\Gamma})$ has to contain only syllables with positive exponents, so it is equal to $ba$ as shown in the figure on the right.
    \begin{figure}[H]
        \centering
        \begin{overpic}[width=0.95\textwidth]{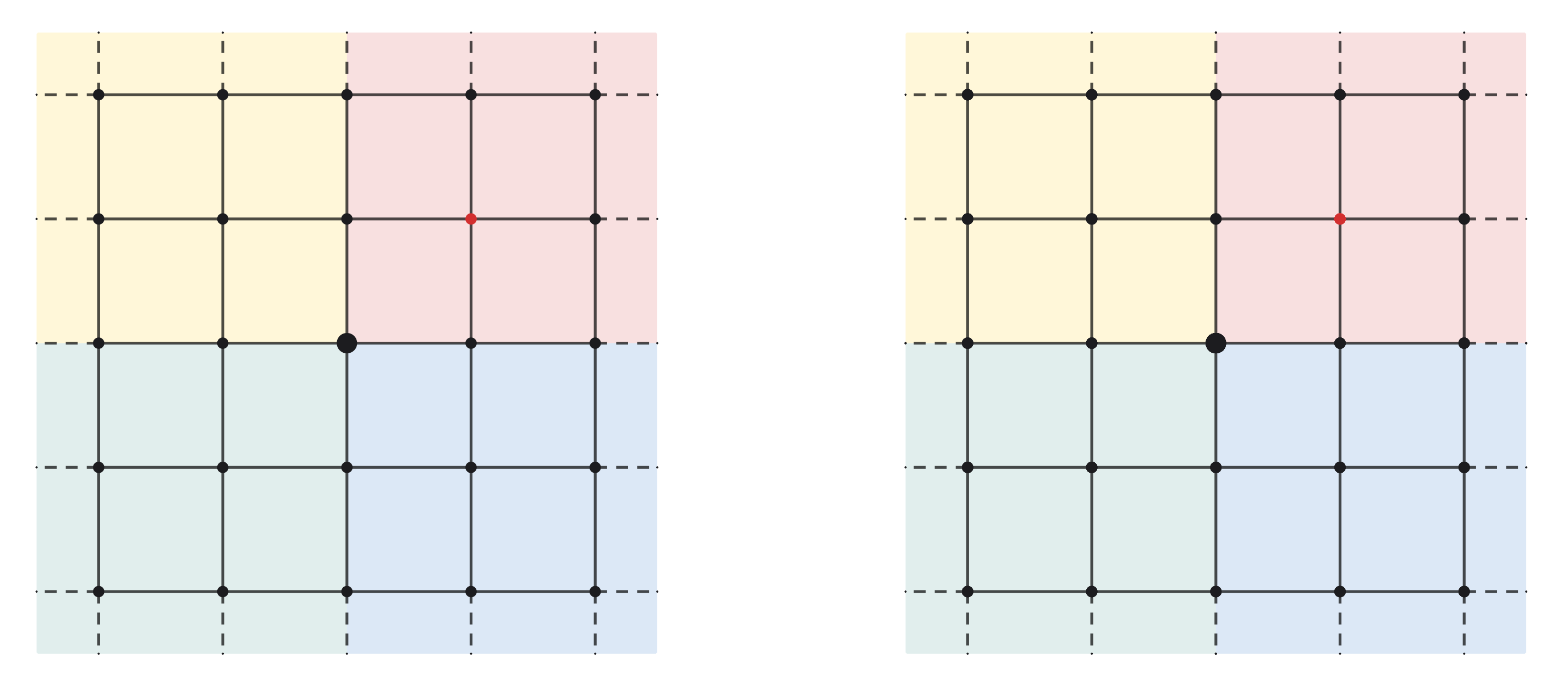}

        \put(6.7, 38.5){\scriptsize $b^2a^{-2}$}
        \put(14.6, 38.5){\scriptsize $b^2a\mo$}
        \put(22.5, 38.5){\scriptsize $b^2$}
        \put(30.4, 38.5){\scriptsize $b^2a$}
        \put(38.3, 38.5){\scriptsize $b^2a^2$}

        \put(61.9, 38.5){\scriptsize $b^2a^{-2}$}
        \put(69.8, 38.5){\scriptsize $b^2a\mo$}
        \put(77.7, 38.5){\scriptsize $b^2$}
        \put(85.6, 38.5){\scriptsize $b^2a$}
        \put(93.5, 38.5){\scriptsize $b^2a^2$}

        \put(6.7, 30.6){\scriptsize $ba^2$}
        \put(14.6, 30.6){\scriptsize $ba$}
        \put(22.5, 30.6){\scriptsize $b$}
        \put(30.4, 30.6){\scriptsize $ba\mo$}
        \put(38.3, 30.6){\scriptsize $ba^{-2}$}

        \put(61.9, 30.6){\scriptsize $ba^{-2}$}
        \put(69.8, 30.6){\scriptsize $ba\mo$}
        \put(77.7, 30.6){\scriptsize $b$}
        \put(85.6, 30.6){\scriptsize $ba$}
        \put(93.5, 30.6){\scriptsize $ba^2$}

        \put(6.7, 22.7){\scriptsize $a ^{-2}$}
        \put(14.6, 22.7){\scriptsize $a ^{-1}$}
        \put(22.5, 22.7){\scriptsize $1$}
        \put(30.4, 22.7){\scriptsize $a $}
        \put(38.3, 22.7){\scriptsize $a^2$}

        \put(61.9, 22.7){\scriptsize $a^{-2}$}
        \put(69.8, 22.7){\scriptsize $a^{-1}$}
        \put(77.7, 22.7){\scriptsize $1$}
        \put(85.6, 22.7){\scriptsize $a$}
        \put(93.5, 22.7){\scriptsize $a^2$}

        \put(6.7, 14.8){\scriptsize $b\mo a^2$}
        \put(14.6, 14.8){\scriptsize $b\mo a$}
        \put(22.5, 14.8){\scriptsize $b\mo$}
        \put(30.4, 14.8){\scriptsize $b\mo a\mo$}
        \put(38.3, 14.8){\scriptsize $b\mo a^{-2}$}

        \put(61.9, 14.8){\scriptsize $b\mo a^{-2}$}
        \put(69.8, 14.8){\scriptsize $b\mo a^{-1}$}
        \put(77.7, 14.8){\scriptsize $b \mo$}
        \put(85.6, 14.8){\scriptsize $b \mo a$}
        \put(93.5, 14.8){\scriptsize $b \mo a^2$}

        \put(6.7, 6.9){\scriptsize $b^{-2}a^{-2}$}
        \put(14.6, 6.9){\scriptsize $b^{-2} a\mo$}
        \put(22.5, 6.9){\scriptsize $b^{-2}$}
        \put(30.4, 6.9){\scriptsize $b^{-2}a$}
        \put(38.3, 6.9){\scriptsize $b^{-2}a^2$}

        \put(61.9, 6.9){\scriptsize $b^{-2}a^{-2}$}
        \put(69.8, 6.9){\scriptsize $b^{-2} a \mo$}
        \put(77.7, 6.9){\scriptsize $b^{-2}$}
        \put(85.6, 6.9){\scriptsize $b^{-2} a$}
        \put(93.5, 6.9){\scriptsize $b^{-2} a^2$}

        \put(48.2, 21.4){$\xrightarrow[]{\phi}$}

        \put(13, -2){$\Cay(T(\Gamma),\{a,b\})$}
        \put(68, -2){$\Cay(A(\Bar{\Gamma}),\{a,b\})$}
\end{overpic}
%,grid,tics=10
        \vspace{0.5cm}
        \caption{The four quadrants in the Cayley graph of the Klein bottle group and $\mathbb{Z}^2$.}
        \label{fig:proofideacaygraphsisom}
    \end{figure}
\end{example}

\begin{remark}
    \label{remcayleygraphproofofislamdoesn'twork}
    Theorem \ref{thmcayraagcongcaytraag} was stated (together with a proof) in an article by Foniqi \cite[Theorem 5.9]{foniqi2024twistedrightangledartingroups}.
    The map there is defined as follows: Let $T(\Gamma)$ be the T-RAAG based on the mixed graph $\Gamma$, and let $A(\Bar{\Gamma})$ be the underlying RAAG based on $\Gamma$. Pick a total order in $V \cup V\mo$ and let $g = g_1 \dots g_n$ be a reduced word over $S$ in $T(\Gamma)$. Write it as a reduced word with the smallest lexicographic order, both in $T(\Gamma)$ and in $A(\bar{\Gamma})$; therefore we obtain two reduced words $w$ and $\bar{w}$, respectively. This representation of elements is unique. Then send $w$ to $\bar{w}$.
    
    But this is not a well-defined map: Consider $T(\Gamma) = \Gp{a,b}{abab\mo}$ and $A(\bar{\Gamma}) = \Gp{a,b}{aba\mo b\mo}$ and choose the total order $b < b\mo < a < a\mo$. Now consider the reduced word $ba$. It is already shortlex shortest, hence $ba$ gets mapped to $ba$. Now consider $a\mo b$. This is not in its shortlex shortest form; in the T-RAAG this is $ba$ and in the RAAG it is $b a \mo$. So now $ba$ gets mapped to $b a \mo$, a contradiction.
    
    Assume we modify the definition of the isomorphism in Foniqi's article \cite{foniqi2024twistedrightangledartingroups} a bit, such that it takes a shortlex shortest representative of an element in the T-RAAG and sends it to itself, considered as an element in the RAAG. Then this is equal to the bijection $\iota$ from above, hence it is a well-defined and bijective map. But this does not give a graph isomorphism: Consider the T-RAAG and RAAG from above and order the generators such that $b < a$. Then $a$ and $ab =_{T(\Gamma)} ba\mo$ are adjacent in $\Cay(T(\Gamma), V)$ as they differ by the generator $b$. Now, $\iota$ sends $a$ to itself and $ab =_{T(\Gamma)} ba\mo$ gets sent to $ba\mo$. But $a$ and $ba \mo$ do not differ by a generator in $A(\Gamma)$.
    
    We conclude that it is necessary to define the map as in Theorem \ref{thmcayraagcongcaytraag}, namely, by inverting syllables depending on their sign, when they would get shuffled as far to the beginning of the word as possible, and then sending them to themselves, considered as elements in the RAAG. In other words, $\tau$ is necessary, $\iota$ does not suffice.
\end{remark}

\begin{corollary}
    Let $\Gamma = (V,E,D,o,t)$ be a mixed graph. Then $(T(\Gamma),d_V)$ is isometric to $(A(\bar{\Gamma}),d_V)$, where $d_V$ denotes the word metric with respect to the standard generating set $V$ on $T(\Gamma)$ and $A(\bar{\Gamma})$, respectively.
\end{corollary}
\begin{proof}
    The statement follows directly from Theorem \ref{thmcayraagcongcaytraag}.
\end{proof}

\begin{corollary}
\label{corcaytraagsmedian}
    Let $\Gamma = (V,E,D,o,t)$ be a mixed graph. The undirected Cayley graph $\Cay(T(\Gamma),V)$ is median.
\end{corollary}
\begin{proof}
    The statement follows directly from Theorem \ref{thmraagcayleygraphismedian} and Theorem \ref{thmcayraagcongcaytraag}.
\end{proof}

\begin{figure}[htbp]
    \centering
    \begin{overpic}[width=1\textwidth]{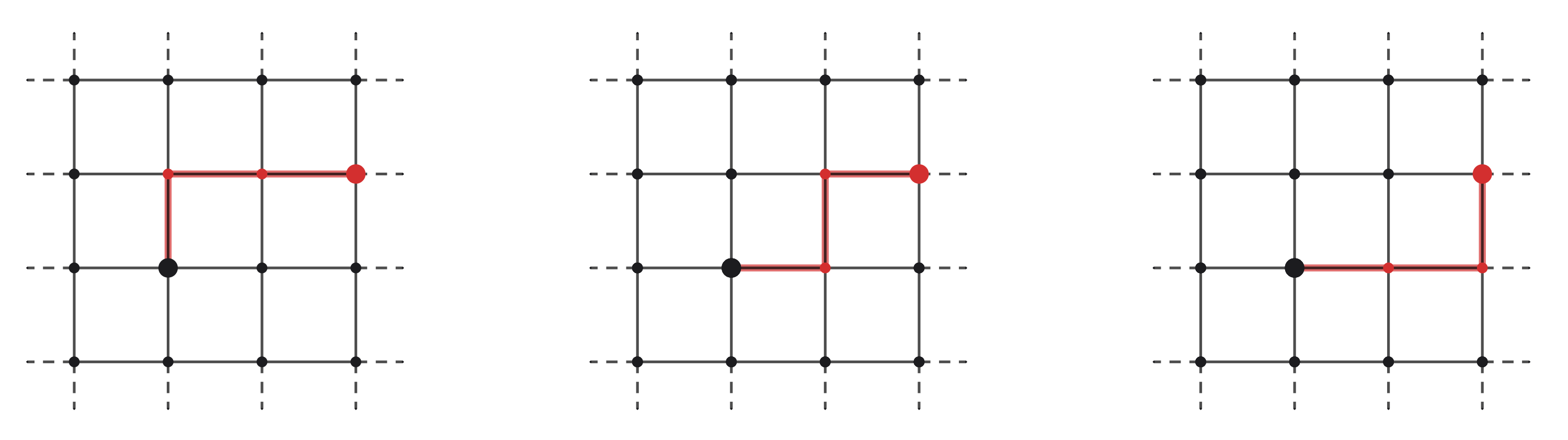}

        \put(5, 23.5){\tiny $b^2 a\mo$}
        \put(11, 23.5){\tiny $b^2$}
        \put(17, 23.5){\tiny $b^2 a$}
        \put(23, 23.5){\tiny $b^2 a^2$}

        \put(5, 17.5){\tiny $ba$}
        \put(11, 17.5){\tiny $b$}
        \put(17, 17.5){\tiny $ba\mo$}
        \put(23, 17.5){\tiny $ ba ^{-2}$}

        \put(5, 11.5){\tiny $a\mo $}
        \put(11, 11.5){\tiny $1$}
        \put(17, 11.5){\tiny $a$}
        \put(23, 11.5){\tiny $a^2$}

        \put(5, 5.5){\tiny $b\mo a$}
        \put(11, 5.5){\tiny $b\mo$}
        \put(17, 5.5){\tiny $b\mo a\mo$}
        \put(23, 5.5){\tiny $b\mo a^{-2}$}

        \put(41, 23.5){\tiny $b^2 a\mo$}
        \put(47, 23.5){\tiny $b^2$}
        \put(53, 23.5){\tiny $b^2 a$}
        \put(59, 23.5){\tiny $b^2 a^2$}

        \put(41, 17.5){\tiny $ba$}
        \put(47, 17.5){\tiny $b$}
        \put(53, 17.5){\tiny $ba\mo$}
        \put(59, 17.5){\tiny $ ba ^{-2}$}

        \put(41, 11.5){\tiny $a\mo $}
        \put(47, 11.5){\tiny $1$}
        \put(53, 11.5){\tiny $a$}
        \put(59, 11.5){\tiny $a^2$}

        \put(41, 5.5){\tiny $b\mo a$}
        \put(47, 5.5){\tiny $b\mo$}
        \put(53, 5.5){\tiny $b\mo a\mo$}
        \put(59, 5.5){\tiny $b\mo a^{-2}$}

        \put(77, 23.5){\tiny $b^2 a\mo$}
        \put(83, 23.5){\tiny $b^2$}
        \put(89, 23.5){\tiny $b^2 a$}
        \put(95, 23.5){\tiny $b^2 a^2$}

        \put(77, 17.5){\tiny $ba$}
        \put(83, 17.5){\tiny $b$}
        \put(89, 17.5){\tiny $ba\mo$}
        \put(95, 17.5){\tiny $ ba ^{-2}$}

        \put(77, 11.5){\tiny $a\mo $}
        \put(83, 11.5){\tiny $1$}
        \put(89, 11.5){\tiny $a$}
        \put(95, 11.5){\tiny $a^2$}

        \put(77, 5.5){\tiny $b\mo a$}
        \put(83, 5.5){\tiny $b\mo$}
        \put(89, 5.5){\tiny $b\mo a\mo$}
        \put(95, 5.5){\tiny $b\mo a^{-2}$}

        \put(31, 13.2){$\to$}
        \put(67, 13.2){$\to$}
        
\end{overpic}
%,grid,tics=10
    \caption{Flipping $4$-cycles in $\Cay\left(\Gp{a,b}{abab\mo},\{a,b\}\right)$. The sequence of geodesics corresponds to the reduced (over $V^\pm$) words $ba\mo a\mo \to a b a\mo \to aab $.}
    \label{fig:flipping 4-cycles}
\end{figure}
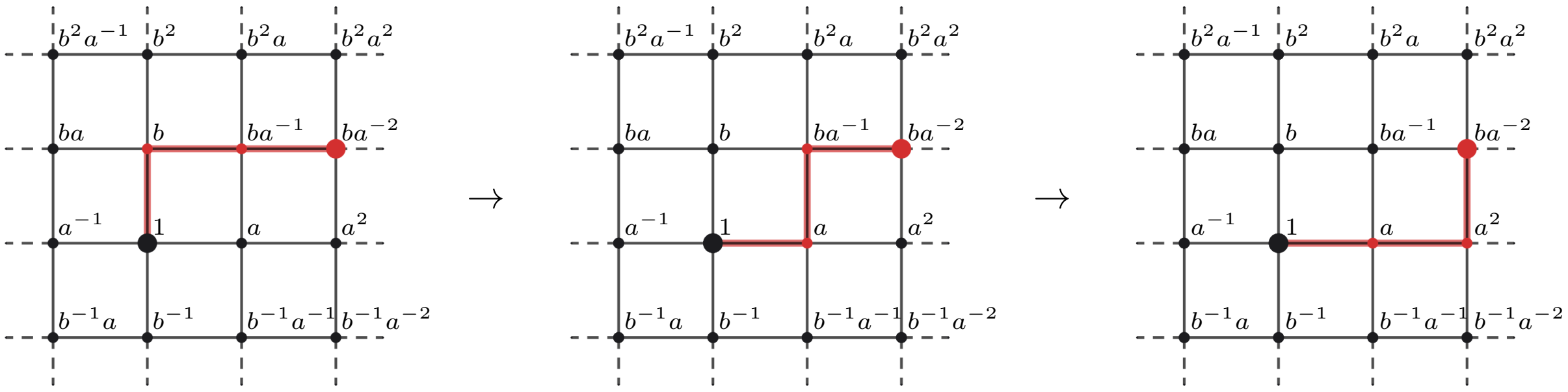

\begin{remark}
    There is also a geometric interpretation of Theorems \ref{thmreducedminimalwordlength} and \ref{thmreducedwordsintraagsgeneratorshuffle}.
    Note that Theorem \ref{thmreducedminimalwordlength} implies that a path in $\Cay(T(\Gamma),V)$ that starts at $1$ is a geodesic if and only if it cannot be shortened by a sequence of \emph{flipping $4$-cycles} and \emph{removing backtracks} in the following sense:
    A path $\gamma'$ in $\Cay(T(\Gamma),V)$ is obtained from another path $\gamma = (x_1,\dots,x_n)$ in $\Cay(T(\Gamma),V)$ by
    \begin{enumerate}[label=(\roman*), font=\normalfont]
         \item \emph{flipping a $4$-cycle}, if there exists some $i \in \{2,\dots,n-1\}$ such that 
         $$
         \gamma' = (x_1,\dots,x_{i-1},y,x_{i+1},\dots,x_n),
         $$ 
         where $x_{i-1},x_i,x_{i+1},y$ define a $4$-cycle in $\Cay(T(\Gamma), V)$;
         \item \emph{removing a backtrack}, if there exists some $i \in \{2,\dots,n-1\}$ such that 
         $$
         \gamma' = (x_1,\dots,x_{i-1},x_{i+2},\dots,x_n),
         $$ 
         where $x_{i-1}$ and $x_{i+1}$ are identical.
    \end{enumerate}
    Further, it follows from Theorem \ref{thmreducedwordsintraagsgeneratorshuffle} that two geodesics in $\Cay(T(\Gamma),V)$ that start at $1$ and end at the same vertex differ by a sequence of flipping $4$-cycles. See Figure \ref{fig:flipping 4-cycles} for an illustration.
    In fact, these are general properties of median graphs \cite[Lemma 1.1.5 and 1.1.6]{genevoismediangraphs}. That is, any path in a median graph is a geodesic if and only if it cannot be shortened by a sequence of flipping $4$-cycles or removing backtracks, and two geodesics in a median graph that have common start and end vertices differ by a sequence of flipping $4$-cycles. This property is, for example, a key ingredient in the proof that the cube completion of a median graph is a $\CAT(0)$ cube complex, as mentioned in the introduction.
\end{remark}

\printbibliography

\end{document}